\documentclass[11pt,a4paper]{amsart}
\usepackage{amsmath,amssymb,amsthm}
\usepackage{enumitem}
\usepackage[hmargin=1in,vmargin=1in]{geometry}
\usepackage{xcolor}
\usepackage[colorlinks=true,linkcolor=teal,citecolor=teal,urlcolor=teal]{hyperref}

\setlist{itemsep=1pt,topsep=3pt}
\theoremstyle{plain}
\newtheorem{theorem}{Theorem}[section]
\newtheorem{proposition}[theorem]{Proposition}
\newtheorem{lemma}[theorem]{Lemma}
\newtheorem{corollary}[theorem]{Corollary}
\theoremstyle{definition}
\newtheorem{definition}[theorem]{Definition}
\newtheorem{construction}[theorem]{Construction}
\theoremstyle{remark}
\newtheorem{remark}[theorem]{Remark}

\numberwithin{equation}{section}

\newcommand{\Z}{\mathbb{Z}}
\newcommand{\Q}{\mathbb{Q}}
\providecommand{\F}{}\renewcommand{\F}{\mathbb{F}}
\DeclareMathOperator{\rank}{rank}
\DeclareMathOperator{\Hom}{Hom}
\DeclareMathOperator{\cont}{cont}
\DeclareMathOperator{\Sym}{Sym}
\DeclareMathOperator{\lift}{lift}
\DeclareMathOperator{\wdd}{wd}
\newcommand{\PF}{\mathrm{PF}^{\mathrm{iso}}}
\newcommand{\Face}{\mathrm{Face}}
\newcommand{\Sp}{\mathrm{Sp}}
\newcommand{\SL}{\mathrm{SL}}
\newcommand{\GL}{\mathrm{GL}}
\newcommand{\Stab}{\mathrm{Stab}}
\newcommand{\Gb}{\overline{G}}
\newcommand{\Gt}{\widetilde{G}}
\newcommand{\cE}{\mathrm{Ed}}
\newcommand{\cL}{\mathrm{Ln}}
\newcommand{\cS}{\Sigma}
\newcommand{\cU}{\mathrm{Nil}}
\newcommand{\cI}{\mathrm{Iso}}
\newcommand{\bB}{\mathrm{Bld}}
\newcommand{\bS}{\mathrm{Rel}_Q}
\newcommand{\bY}{\mathrm{Gen}_{g-1}}
\newcommand{\bZ}{\mathrm{Gen}_{g-2}}
\newcommand{\fg}{\mathrm{Gen}_K}
\newcommand{\Far}{\mathrm{Far}}
\newcommand{\Lf}{\mathsf{L}}
\newcommand{\vs}{\vec\sigma}
\newcommand{\NF}{\mathrm{NF}}
\newcommand{\His}{\operatorname{Heis}}
\newcommand{\Um}{\mathrm{Um}}
\newcommand{\St}{\mathrm{St}}
\newcommand{\Zk}{Z(k)}
\newcommand{\qd}{{\mathrm{Sq}}}

\begin{document}

\title{Presentations of congruence subgroups of $\mathrm{Sp}(2g,\mathbb{Z})$}

\author{Swarup Bhowmik}
\address{Department of Mathematics, Indian Institute of Science Education and Research Bhopal, Bhopal Bypass Road, Bhauri, Bhopal 462 066, Madhya Pradesh, India\newline\texttt{swarupbhowmik@iiserb.ac.in}}

\author{Dev Krishna}
\address{Department of Mathematics, Indian Institute of Science Education and Research Bhopal, Bhopal Bypass Road, Bhauri, Bhopal 462 066, Madhya Pradesh, India\newline\texttt{dev22@iiserb.ac.in}}

\author{Kashyap Rajeevsarathy}
\address{Department of Mathematics, Indian Institute of Science Education and Research Bhopal, Bhopal Bypass Road, Bhauri, Bhopal 462 066, Madhya Pradesh, India\newline\texttt{kashyap@iiserb.ac.in}}


\begin{abstract}
Let $\Gamma_g(k)$ be the level $k$ principal congruence subgroup of $\mathrm{Sp}(2g,\Z)$. For all $g\ge2$ and $k\ge2$, we give presentations of $\Gamma_g(k)$ relative to the stabilizers of lines, by applying Brown's method to the action of $\Gamma_g(k)$ on Putman's complex of isotropic partial frames. The line stabilizers are extensions of $\Gamma_{g-1}(k)$ by Heisenberg lattices, the quotient complex is finite and is described by congruences mod $k$, and all relations are given by explicit integral matrices. For $g\ge3$, the relators correspond to the $2$-simplices of the quotient. For $g=2$, a comparison with the Tits building of $\mathrm{Sp}_4(\Q)$ and a Minkowski-type descent give a finite presentation of $\Gamma_2(k)$ relative to $\mathrm{SL}(2,\Z)[k]$, and Borel--Serre duality and work of Capovilla-Searle show that at least $\dim H^4(\Gamma_2(k),\Q)$ of its square relators are needed. As an application, we present every group between $\Gamma_g(k)$ and $\Sp(2g,\Z)$, including $\Gamma_{g,0}(k)$ and $\Gamma_{g,1}(k)$.
\end{abstract}

\maketitle

\section{Introduction}\label{sec:intro}

Let $\Sp(2g,\Z)$ be the integral symplectic group of genus $g$, and for $k\ge2$ let
\[\Gamma_g(k)=\ker\bigl(\Sp(2g,\Z)\to\Sp(2g,\Z/k\Z)\bigr)\]
be the level $k$ principal congruence subgroup. The finite index subgroups of $\Sp(2g,\Z)$ appear naturally in the theory of Siegel modular forms, and they also arise as images of finite index subgroups of mapping class groups under the symplectic representation. Being an arithmetic group, $\Gamma_g(k)$ is finitely presentable~\cite{BoS}, but explicit presentations are known only in special cases, which we discuss at the end of this section. We derive presentations of $\Gamma_g(k)$, relative to the stabilizers of lines, for all $g\ge2$ and $k\ge2$, and for $g=2$ the presentation is finite.

Our main tool is a theorem of Brown~\cite{Brown}, which presents a group acting on a simply connected complex in terms of the stabilizers of representatives of its cells. We apply it to the action of $\Gamma_g(k)$ on the complex of isotropic partial frames $\PF(\Z^{2g})$. Its vertices are the lines $v^\pm=\{v,-v\}$ spanned by primitive vectors, and its simplices are the sets of lines whose representatives form a basis of an isotropic direct summand (Definition~\ref{def:isotropic}). Putman~\cite{Putman} showed that $\PF(\Z^{2g})$ is $(g-2)$-connected, which is the only topological input that we require for $g\ge3$. The quotient $Y_g(k)$ is a finite simplicial complex whose vertices are the lines of $(\Z/k\Z)^{2g}$, and whose simplices of dimension at most $2$ are the isotropic frames mod $k$ of length at most $3$ (Theorem~\ref{thm:quotient}). The vertex stabilizers are conjugate to
\[H(k)\cong \Zk\times\bigl(\His_{2g-1}(k)\rtimes\Gamma_{g-1}(k)\bigr),\]
where $\Zk=\{\pm I\}\cap\Gamma_g(k)$ and $\His_{2g-1}(k)$ is a lattice in the $(2g-1)$-dimensional Heisenberg group (Proposition~\ref{prop:H1pres}).

\begin{theorem}[Theorem~\ref{thm:main}]\label{thm:introA}
Let $g\ge3$ and $k\ge2$. Then $\Gamma_g(k)$ has a presentation, relative to $\Gamma_{g-1}(k)$, with one copy $H_\ell$ of $H(k)$ for each vertex $\ell$ of $Y_g(k)$, one letter $t_\varepsilon$ for each edge $\varepsilon$ of $Y_g(k)$ outside a fixed spanning tree, the edge relations (E1)--(E8) of Proposition~\ref{prop:Egeneral}, and one relator $r_s$ for each $2$-simplex $s$ of $Y_g(k)$.
\end{theorem}

All ingredients of this presentation, including the edge relations and the relators, are given by explicit formulas in integral matrices. Construction~\ref{con:trace} assigns to any closed edge path in $\PF(\Z^{2g})$ its relator, and $\Gamma_{g-1}(k)$ is treated as a given group of matrices (Remark~\ref{rem:iterate}).

\begin{theorem}[Theorem~\ref{thm:genus2}, Lemma~\ref{lem:orbits}(b) and Proposition~\ref{prop:lowerbound}]\label{thm:introB}
Let $k\ge2$. Then $\Gamma_2(k)$ has a presentation, finite relative to $\SL(2,\Z)[k]$, with the factors, letters and edge relations of Theorem~\ref{thm:introA} (for $g=2$ these are (E1)--(E5)), one relator for each orbit of Farey triangles, and $|\Sp(4,\Z/k\Z)|/32$ square relators ($90$ if $k=2$). At least $\dim_\Q H^4(\Gamma_2(k),\Q)$ of the square relators are needed. For $k=p$ prime, this is at least $16$ if $p=2$ and at least $p^4\bigl(\frac{p-1}{2}\bigr)^2$ if $p\ge3$.
\end{theorem}

For $g=2$, the complex $X=\PF(\Z^4)$ is a graph, and so Brown's theorem requires normal generators of $\pi_1(X)$. Filling in the Farey triangles of $X$ gives a complex that is homotopy equivalent to the Tits building of $\Sp_4(\Q)$, whose fundamental group is generated by apartments (Theorem~\ref{thm:pi1X}). The apartments form infinitely many orbits, but a Minkowski-type descent (Lemma~\ref{lem:descent}) shows that the apartments spanned by symplectic bases of $\Z^4$ suffice. Hence, attaching a $2$-cell to each such square yields a simply connected complex (Theorem~\ref{thm:sc}). The lower bound follows from Borel--Serre duality~\cite{BoS} and recent work of Capovilla-Searle~\cite{CS}, and for $p=3$ it equals $81$ by a computation of Hoffman and Weintraub~\cite{HW}. In Section~\ref{sec:examples}, we treat the cases $k=2$ and $k=3$, where $Y_2(k)$ is the collinearity graph of the generalized quadrangle $W(k)$ and the square relators correspond to its apartments. We describe the resulting presentations explicitly, and we show that $H_1(\Gamma_2(3),\Z)$ surjects onto $(\Z/3\Z)^{10}\oplus\Z/2\Z$. In general, $\SL(2,\Z)[k]$ is used as a black box, and Remark~\ref{rem:absolute} records its known explicit structure.

Finally, Construction~\ref{con:word} expresses any element of $\Gamma_g(k)$ as a word in our presentation, which allows us to present the groups between $\Gamma_g(k)$ and $\Sp(2g,\Z)$. We write elements of $\Sp(2g,\Z)$ in block form $\bigl(\begin{smallmatrix}A_{11}&A_{12}\\A_{21}&A_{22}\end{smallmatrix}\bigr)$ with respect to the basis $(a_1,\dots,a_g,b_1,\dots,b_g)$, and we put
\[\Gamma_{g,0}(k)=\bigl\{A_{21}\equiv0\bigr\}\quad\text{and}\quad\Gamma_{g,1}(k)=\bigl\{A_{21}\equiv0,\ A_{11}\equiv A_{22}\equiv I\bigr\},\]
where the congruences are taken mod $k$. For $g=1$, these are the classical groups $\Gamma_0(k)$ and $\Gamma_1(k)$.

\begin{theorem}[Theorem~\ref{thm:app} and Corollaries~\ref{cor:Gamma1} and~\ref{cor:Gamma0}]\label{thm:introC}
Let $g,k\ge2$, and let $\Delta$ be a group with $\Gamma_g(k)\subseteq\Delta\subseteq\Sp(2g,\Z)$. Then a presentation of the finite group $\Delta/\Gamma_g(k)$, together with the presentation of $\Gamma_g(k)$ in Theorems~\ref{thm:introA} and~\ref{thm:introB}, determines a presentation of $\Delta$ relative to the same factors $H_\ell$. In particular, we obtain presentations of $\Gamma_{g,0}(k)$ and $\Gamma_{g,1}(k)$.
\end{theorem}

For $\Gamma_{g,1}(k)$, the only new generators are the $g(g+1)/2$ elementary unipotent matrices $\bigl(\begin{smallmatrix}I&S\\0&I\end{smallmatrix}\bigr)$, and their $k$-th powers lie in a single vertex group.

Theorem~\ref{thm:introA} is a direct application of Brown's theorem, and its content lies in the computation of its ingredients. The main new features of this paper are the finite presentation for $g=2$ and the lower bound on its size.

Brendle, Margalit and Putman~\cite[Section~3]{BMP} used the same complex, which they call the complex of lax isotropic bases, to derive an infinite presentation of $\Gamma_g(2)$ for $g\ge3$. They use Putman's presentation theorem~\cite{PutmanPres}, which requires a $2$-connected quotient. The quotient $Y_g(2)$ is $2$-connected for $g\ge4$~\cite[Propositions~3.3 and~3.4]{BMP}, and for $g=3$ they first attach further cells~\cite[Proposition~3.5]{BMP}. Their presentation has one factor for each vertex of the infinite complex. We extend their results to all levels $k\ge2$ and to $g=2$. Brown's method imposes no connectivity condition on the quotient, and it yields finitely many factors and letters. Kobayashi~\cite{Kobayashi} gave a finite presentation of the level $2$ congruence subgroup of $\GL(n,\Z)$. Our descent is a homotopical analogue of the unimodular apartment theorem of Ash and Rudolph~\cite{AR}, and for symplectic groups, the generation of the Steinberg module by integral apartment classes appears in~\cite{BS,BPS}. Capovilla-Searle~\cite{CS} identified the quotient of the Tits building of $\Sp_{2g}(\Q)$ by $\Gamma_g(p)$ with a building over $\F_p$ decorated by $\pm$-orientations, which is analogous to our $Y_g(p)$ (Remark~\ref{rem:regular}). For $g=k=2$, the Birman--Hilden theorem~\cite[Chapter~9]{FM} provides another route. It shows that $\Gamma_2(2)/\{\pm I\}$ is a quotient of the pure mapping class group of a sphere with six marked points, and so we make no claim of novelty in this case. Br\"uck and Sroka~\cite{BS} gave another proof of the connectivity of $\PF(\Z^{2g})$, and this complex also appears in~\cite{KL,BPS}.

We recall the necessary background in Section~\ref{sec:prelim}, compute the quotient complex and the stabilizers in Section~\ref{sec:level}, and prove Theorems~\ref{thm:introA}, \ref{thm:introB} and~\ref{thm:introC} in Sections~\ref{sec:stabilizers}, \ref{sec:genus2} and~\ref{sec:app}. Finally, we work out the cases $g=2$ and $k=2,3$ in Section~\ref{sec:examples}.

\section{Preliminaries}\label{sec:prelim}

\subsection{The complex of isotropic partial frames}
A \emph{symplectic lattice} of rank $2g$ is a free abelian group $V$ of rank $2g$ equipped with an alternating bilinear form $\omega$ with values in $\Z$, such that the map $v\mapsto\omega(v,-)$ is an isomorphism from $V$ onto $\Hom(V,\Z)$. Every symplectic lattice of rank $2g$ is isomorphic to $\Z^{2g}$ with the standard form~\cite[Chapter~IV]{Newman}. A vector of $V$ is \emph{primitive} if it lies in a basis of $V$, or equivalently, if the gcd of its coordinates is $1$. A \emph{line} is a set $v^\pm=\{v,-v\}$, where $v$ is primitive. A subgroup $L$ of $V$ is \emph{isotropic} if $\omega(L,L)=0$, and it is a \emph{direct summand} if $V=L\oplus L'$ for some subgroup $L'$ of $V$.

\begin{definition}[{\cite[Definition~6.8]{Putman}}]\label{def:isotropic}
Let $V$ be a symplectic lattice. The \emph{complex of isotropic partial frames} $\PF(V)$ is the simplicial complex whose vertices are the lines of $V$, and in which a set $\{v_1^\pm,\dots,v_j^\pm\}$ of distinct lines spans a simplex if $(v_1,\dots,v_j)$ is a basis of an isotropic direct summand of $V$.
\end{definition}

The complex $\PF(V)$ coincides with Putman's complex of unimodular isotropic lines~\cite{Putman}, with the complex of lax isotropic bases $\mathrm{IB}_g(\Z)$ of~\cite{BMP}, and with the complex $I_g$ of~\cite{BPS}. We will use the following connectivity result.

\begin{theorem}[{\cite[Proposition~6.13]{Putman}, see also \cite[Proposition~3.4]{BMP} and \cite[Lemmas~3.14 and~3.15]{BS}}]\label{thm:conn-main}
Let $V$ be a symplectic lattice of rank $2g$. Then $\PF(V)$ is a $(g-1)$-dimensional complex that is $(g-2)$-connected, and in fact Cohen--Macaulay. In particular, $\PF(V)$ is connected for $g\ge2$, and simply connected for $g\ge3$.
\end{theorem}

For $g=2$, we will also require the symplectic Tits building. For a subgroup $L$ of $V$, we denote by $L_\Q$ the $\Q$-span of $L$ in $V_\Q=V\otimes\Q$. The following lemma is standard.

\begin{lemma}[{\cite[Chapter~II]{Newman}, \cite[Chapter~III]{Artin}}]\label{lem:saturation}
Let $V$ be a symplectic lattice of rank $2g$. The map $L\mapsto L_\Q$ is an inclusion-preserving bijection from the set of direct summands of $V$ onto the set of subspaces of $V_\Q$, with inverse $U\mapsto U\cap V$, and $\rank L=\dim L_\Q$. It restricts to an isomorphism from the poset $\cI(V)$ of nonzero isotropic direct summands of $V$ onto the poset of nonzero isotropic subspaces of $V_\Q$, whose order complex is the spherical building of $\Sp(V_\Q)$~\cite[Section~6.6]{AB}. In particular, every element of $\cI(V)$ has rank at most $g$.
\end{lemma}

\subsection{Relative presentations}
Let $\{H_i\}$ be a family of groups, let $\mathrm{Ltr}$ be a set of letters, and let $\mathrm{Rel}$ be a subset of the free product $\Pi=\mathop{\ast}_iH_i\ast F(\mathrm{Ltr})$. The \emph{relative presentation} $\langle H_i,\ \mathrm{Ltr}\mid\mathrm{Rel}\rangle$ denotes the group $\Pi/\langle\!\langle\mathrm{Rel}\rangle\!\rangle$. Substituting presentations of the groups $H_i$ turns a relative presentation into an ordinary presentation. We allow all the sets involved to be infinite. We will require the following standard description of presentations of group extensions (see~\cite[Chapter~10]{Johnson}).

\begin{lemma}[Extensions]\label{lem:ext}
Let $N$ be a normal subgroup of a group $\Delta$, given by a relative presentation $N\cong\langle H_i,\ \mathrm{Ltr}\mid\mathrm{Rel}_N\rangle$, and let $\Delta/N=\langle Q_j,\ Y\mid\bS\rangle$ be a relative presentation. Suppose that each $Q_j$ is a subgroup of $\Delta$ that maps isomorphically onto the corresponding factor of $\Delta/N$. For $y\in Y$, choose $y^*\in\Delta$ that maps to $y$. For $s\in\bS$, let $w_s$ be a word in the generators of $N$ that represents the element $s(Y^*)\in N$ obtained by evaluating $s$ in $\Delta$. For $y$ in $Y^*$ or in a generating set of some $Q_j$, and for $x$ in a generating set of some $H_i$ or $x\in\mathrm{Ltr}$, let $w_{y,x}$ be a word in the generators of $N$ that represents $yxy^{-1}$. Then
\[\Delta\cong\bigl\langle H_i,\ Q_j,\ \mathrm{Ltr}\cup Y^*\bigm|\mathrm{Rel}_N,\ s(Y^*)=w_s\ (s\in\bS),\ yxy^{-1}=w_{y,x}\bigr\rangle.\]
If $\Delta=N\rtimes Q$ and the $Q_j$ and $Y^*$ are taken in $Q$, then each $w_s$ is the empty word.
\end{lemma}
\begin{proof}
Let $P$ denote the presented group, and let $N_P$ be the subgroup of $P$ generated by the $H_i$ and $\mathrm{Ltr}$. We first show that $N_P$ is normal in $P$. By the conjugation relations, we have $yN_Py^{-1}\subseteq N_P$ for each generator $y$ of $P$ that lies outside $N_P$. Conversely, let $x$ be a generator of $N_P$, and let $w'$ be a word in the generators of $N$ that represents $y^{-1}xy$ in $N$. Observe that $yw'y^{-1}$ equals a word in the generators of $N$ that represents $x$, and so it equals $x$ in $P$ by the relations $\mathrm{Rel}_N$. From this, it follows that $y^{-1}N_Py\subseteq N_P$, and hence $N_P$ is normal in $P$. Next, we note that the natural map from $\langle H_i,\ \mathrm{Ltr}\mid\mathrm{Rel}_N\rangle$ onto $N_P$ is injective, as its composite with the map $P\to\Delta$ is the given isomorphism onto $N$. Moreover, killing $N_P$ in $P$ leaves the relative presentation of $\Delta/N$, and so $P/N_P\cong\Delta/N$. Therefore, the five lemma shows that the natural map $P\to\Delta$ is an isomorphism, which establishes the result.
\end{proof}

\subsection{Brown's theorem}\label{sec:Brown}
Let $\Gamma$ be a group acting cellularly on a connected CW complex $X$. We assume that the action is \emph{without inversions}, that is, any element that stabilizes an edge fixes its endpoints. We now recall Brown's construction from~\cite[Sections~1--3]{Brown}. It requires the following data.
\begin{enumerate}[label=(\roman*)]
\item A $\Gamma$-invariant orientation of the edges of $X$. The oriented edges are called \emph{positive}, and for an oriented edge $e$ we denote its origin by $o(e)$ and its terminus by $t(e)$.
\item A \emph{tree of representatives} $T\subseteq X$, that is, a tree whose vertex set $V_T$ is a set of representatives of the vertices of $X$ modulo $\Gamma$.
\item A set $E^+$ of representatives of the positive edges modulo $\Gamma$, such that $E^+$ contains the edges of $T$ and $o(e)\in V_T$ for each $e\in E^+$.
\item For each $e\in E^+$, the vertex $w(e)\in V_T$ that is equivalent to $t(e)$, and an element $g_e\in\Gamma$ with $t(e)=g_ew(e)$, where $g_e=1$ whenever $e$ is an edge of $T$.
\end{enumerate}
Let $\Gt$ be the group given by the relative presentation with factor groups $\Gamma_v$ for $v\in V_T$, letters $\hat g_e$ for $e\in E^+$, and relations
\[\hat g_e=1\ (e\in T),\qquad\hat g_e^{-1}\,x\,\hat g_e=g_e^{-1}xg_e\quad(e\in E^+,\ x\text{ in a generating set of }\Gamma_e),\]
where $x$ is regarded as an element of $\Gamma_{o(e)}$ on the left side, and as an element of $\Gamma_{w(e)}$ on the right side. Equivalently, $\Gt$ is the fundamental group of the graph of groups on $\Gamma\backslash X^{(1)}$ with vertex groups $\Gamma_v$ and edge groups $\Gamma_e$~\cite[Section~I.5]{Serre}. The assignment $\hat g_e\mapsto g_e$ defines a surjection $\phi$ from $\Gt$ onto $\Gamma$.

Next, we recall how Brown associates a relator with a closed edge path. Every edge $\eta$ of $X$ with $o(\eta)=v\in V_T$ can be written uniquely in one of two forms. Either $\eta=he$ with $e\in E^+$, $o(e)=v$ and $h\in\Gamma_v$, or $\eta=hg_e^{-1}\bar e$ with $e\in E^+$, $w(e)=v$ and $h\in\Gamma_v$, where $\bar e$ denotes the edge $e$ with the reversed orientation. The \emph{associated element} of $\eta$ is $hg_e$ in the first case and $hg_e^{-1}$ in the second case, and $t(\eta)$ lies in the translate of $V_T$ by the associated element. Now let $\alpha=(\eta_1,\dots,\eta_n)$ be a closed edge path at $v_0\in V_T$. We define $g_i$ inductively as the associated element of $(g_1\cdots g_{i-1})^{-1}\eta_i$, and we put $\hat g_i=h\hat g_e^{\pm1}$ according to the form of this edge. The \emph{relator} of $\alpha$ is
\[r_\alpha=\hat g_1\cdots\hat g_n(g_1\cdots g_n)^{-1}\in\Gt,\]
where $g_1\cdots g_n\in\Gamma_{v_0}$ is regarded as an element of the factor $\Gamma_{v_0}$.

\begin{theorem}[Brown {\cite[Theorems 1$'$ and 2, Proposition 1]{Brown}}]\label{thm:Brown}
Under the hypotheses above, the following hold.
\begin{enumerate}[label=(\roman*)]
\item The relator $r_\alpha$ depends only on the homotopy class of $\alpha$ in the $1$-skeleton $X^{(1)}$, and not on the choices of the elements $h$. The assignment $[\alpha]\mapsto r_\alpha$ is an isomorphism from $\pi_1(X^{(1)},v_0)$ onto $\ker\phi$. Moreover, for a closed edge path $\alpha$ and $\gamma\in\Gamma$, the classes in $\ker\phi$ determined by $\alpha$ and by $\gamma\alpha$, via a change of basepoint to $V_T$, lie in the same conjugacy class of $\Gt$.
\item If $X$ is simply connected, and $F$ is a set of representatives of the $2$-cells modulo $\Gamma$ whose boundary paths start in $V_T$, then $\phi$ induces an isomorphism $\Gt/\langle\!\langle r_{\partial c}\mid c\in F\rangle\!\rangle\cong\Gamma$.
\end{enumerate}
\end{theorem}

\section{Coordinates, the quotient complex and stabilizers}\label{sec:level}

From now on, we fix $k\ge2$ and write $R=\Z/k\Z$. For $g\ge1$, let $\pi\colon\Sp(2g,\Z)\to\Sp(2g,R)$ be reduction mod $k$, so that $\Gamma_g(k)=\ker\pi$. For $g=1$ this is the principal congruence subgroup $\SL(2,\Z)[k]$ of $\SL(2,\Z)$, and for $g=0$ it is the trivial group. We write $\SL(2,\Z)[k]$ rather than $\Gamma_1(k)$ for this group, to avoid confusion with the classical congruence subgroup $\Gamma_1(k)$.

We fix the following conventions. Vectors are columns, and matrices act on the left. We write $[x,y]=xyx^{-1}y^{-1}$. For $x\in\Z^n$, we denote by $\cont(x)$ the gcd of the coordinates of $x$, so that $x$ is primitive exactly when $\cont(x)=1$. For $\bar x\in R^n$, we denote by $\bar x^\circ\in\{0,\dots,k-1\}^n$ its standard representative, and the symbol $\equiv$ denotes congruence mod $k$. A vector $\bar x\in R^n$ is \emph{unimodular} if $\gcd(\bar x^\circ_1,\dots,\bar x^\circ_n,k)=1$, and we denote the set of unimodular vectors by $\Um_n(R)$. We write lines as $v^\pm=\{v,-v\}$ over $\Z$, and as $\bar x^\pm=\{\bar x,-\bar x\}$ over $R$.

\subsection{Coordinates}\label{sec:elem}
Let $\Bbbk\in\{\Z,R\}$, and let $V_\Bbbk=\Bbbk^{2g}$ with the ordered basis $(a_1,b_1,\dots,a_g,b_g)$ and the symplectic form given by $\omega(a_i,b_j)=\delta_{ij}$ and $\omega(a_i,a_j)=\omega(b_i,b_j)=0$. Then for $x\in V_\Bbbk$ we have
\begin{equation}\label{eq:extract}
\omega(a_i,x)=x_{b_i}\quad\text{and}\quad\omega(x,b_i)=x_{a_i}.
\end{equation}
We write $V=V_\Z$, $G=\Sp(2g,\Z)$, $\Gb=\Sp(2g,R)$ and $\Gamma=\Gamma_g(k)$. Let $W$ be the span of the $a_i$ and $b_i$ with $i\ge2$, and let $W_2$ be the span of those with $i\ge3$. For $x\in V$, we denote by $x_W$ and $x_{W_2}$ the corresponding projections of $x$. We regard $\Sp(W)$ and $\Sp(W_2)$ as the subgroups of $G$ that fix the remaining basis vectors. The ordered bases $(a_2,b_2,\dots,a_g,b_g)$ and $(a_3,b_3,\dots,a_g,b_g)$ identify $\Sp(W)[k]=\Sp(W)\cap\Gamma$ with $\Gamma_{g-1}(k)$, and $\Sp(W_2)[k]$ with $\Gamma_{g-2}(k)$.

We will use the following elements of $G$, which we describe by their action on the basis vectors that they move. All other basis vectors are fixed.
\begin{enumerate}[label=(\roman*)]
\item For $\Xi\in\SL(2,\Z)$ and $1\le i\le g$, the element $J_i(\Xi)$ sends $a_i\mapsto\Xi_{11}a_i+\Xi_{21}b_i$ and $b_i\mapsto\Xi_{12}a_i+\Xi_{22}b_i$.
\item For a tuple $I=(i_1,\dots,i_n)$ of distinct indices and $B\in\GL(n,\Z)$, the element $m_I(B)$ sends $a_{i_s}\mapsto\sum_tB_{ts}a_{i_t}$ and $b_{i_s}\mapsto\sum_t(B^{-\mathsf T})_{ts}b_{i_t}$.
\item For a permutation $\varpi$ of $\{1,\dots,g\}$, the element $P_\varpi$ sends $a_i\mapsto a_{\varpi(i)}$ and $b_i\mapsto b_{\varpi(i)}$. We write $P_{12}$ for the transposition of $1$ and $2$, and $P_{123}$ for the cycle $1\mapsto2\mapsto3\mapsto1$.
\item For $\chi\in\{\pm1\}^r$ with $r\le g$, the element $D_\chi$ multiplies $a_i$ and $b_i$ by $\chi_i$ for $i\le r$.
\item For $v\in V$, the transvection $\tau_{k,v}$ sends $x\mapsto x-k\,\omega(x,v)v$. It lies in $\Gamma$, and $A\tau_{k,v}A^{-1}=\tau_{k,Av}$ for all $A\in G$.
\end{enumerate}
For $r\le g$, let $G_r=\{A\in G\mid Aa_i=a_i\text{ for }i\le r\}$, and let $\Gb_r$ be the analogous subgroup of $\Gb$. Let $H=\Stab_G(a_1^\pm)$ and $K=\Stab_G(a_1^\pm)\cap\Stab_G(a_2^\pm)$, and let $\bar H$ and $\bar K$ be the analogous subgroups of $\Gb$. We now introduce coordinates on these groups.

\begin{definition}\label{def:U}
Let $r\in\{1,2\}$ with $r\le g$, and write $W_{>1}=W$ and $W_{>2}=W_2$. Let $M\in M_r(\Bbbk)$ and $w=(w_1,\dots,w_r)\in W_{>r}(\Bbbk)^r$ satisfy
\begin{equation}\label{eq:compat}
M_{ij}-M_{ji}=\omega(w_i,w_j)\quad\text{for }i,j\le r.
\end{equation}
We define $U(M,w)$ to be the map that fixes $a_1,\dots,a_r$, sends $b_i\mapsto b_i+w_i+\sum_{j\le r}M_{ji}a_j$ for $i\le r$, and sends $z\mapsto z+\sum_{j\le r}\omega(w_j,z)a_j$ for $z\in W_{>r}$. For $r=1$, we put $A(c,w,h)=U((c),w)\,h$, where $c\in\Bbbk$, $w\in W_\Bbbk$ and $h\in\Sp(W_\Bbbk)$.
\end{definition}

\begin{proposition}\label{prop:coords}
Let $r\in\{1,2\}$ with $r\le g$.
\begin{enumerate}[label=(\roman*)]
\item Every element of $\Sp(2g,\Bbbk)$ that fixes $a_1,\dots,a_r$ can be written uniquely as $U(M,w)h$ with \eqref{eq:compat} and $h\in\Sp(W_{>r}(\Bbbk))$, and every such product is symplectic. Consequently, $H$ consists of the elements $\pm A(c,w,h)$, and $K$ consists of the elements $D_\chi U(M,w)h$ with $r=2$. Moreover, the map $D_\chi U(M,w)h\mapsto(\chi,h)$ is a homomorphism from $K$ to $\{\pm1\}^2\times\Sp(W_2)$.
\item Let $\Omega$ be the matrix with $\Omega_{ji}=\omega(w_j,w'_i)$. Then
\begin{gather*}
U(M,w)\,U(M',w')=U(M+M'+\Omega,\,w+w'),\\
hU(M,w)h^{-1}=U\bigl(M,(hw_1,\dots,hw_r)\bigr),\\
D_\chi U(M,w)D_\chi=U\bigl(D_\chi MD_\chi,(\chi_1w_1,\dots,\chi_rw_r)\bigr).
\end{gather*}
\item For $r=1$, we have
\begin{gather}
A(c,w,h)A(c',w',h')=A\bigl(c+c'+\omega(w,hw'),\,w+hw',\,hh'\bigr),\label{eq:Amult}\\
A(c,w,h)^{-1}=A(-c,-h^{-1}w,h^{-1}),\notag\\
[A(c,w,1),A(c',w',1)]=A(2\omega(w,w'),0,1),\label{eq:Ncomm}\\
A(c,w,h)A(c',w',h')A(c,w,h)^{-1}\notag\\
=A\bigl(c'+\omega(w,hw')-\omega(w+hw',\tilde hw),\ w+hw'-\tilde hw,\ \tilde h\bigr),\label{eq:Aconj}
\end{gather}
where $\tilde h=hh'h^{-1}$.
\end{enumerate}
\end{proposition}
\begin{proof}
(i) Let $A$ be an element that fixes $a_1,\dots,a_r$. By \eqref{eq:extract} and the invariance of $\omega$, the $b_j$-coefficient of $Ab_i$ for $j\le r$ equals $\omega(a_j,Ab_i)=\omega(Aa_j,Ab_i)=\delta_{ji}$. Similarly, the $b_j$-coefficient of $Az$ is $0$ for $z\in W_{>r}$. Hence, we can write $Ab_i=b_i+w_i+\sum_jM_{ji}a_j$ and $Az=hz+\sum_j\lambda_j(z)a_j$, for some $M$, $w$, $h$ and linear functionals $\lambda_j$. The identities $\omega(Az,Az')=\omega(z,z')$, $\omega(Ab_j,Az)=0$ and $\omega(Ab_i,Ab_j)=0$ now give $h\in\Sp(W_{>r})$, $\lambda_j(z)=\omega(w_j,hz)$ and \eqref{eq:compat}, respectively. It follows that $A=U(M,w)h$. Reading the same identities in reverse shows that every such product preserves $\omega$. For the groups $H$ and $K$, we apply this to $-A$ and to $D_\chi A$, respectively, where $Aa_i=\chi_ia_i$.

(ii) and (iii). These identities follow by evaluating both sides on the $b_i$ and on $z\in W_{>r}$. The formula \eqref{eq:Aconj} follows from \eqref{eq:Amult} and the formula for the inverse.
\end{proof}

By \eqref{eq:Amult}, the elements $A(c,0,1)$ and $-I$ are central in $H$, and the map $h\mapsto A(0,0,h)$ is a homomorphism. We will often write $h$ for $A(0,0,h)$.

\subsection{Isotropic frames and lifts}\label{sec:frames}

\begin{definition}\label{def:frame}
An \emph{isotropic frame} in $V$ is a tuple $(v_1,\dots,v_j)$ that is part of a basis of $V$ and satisfies $\omega(v_i,v_l)=0$ for all $i,l$. An \emph{isotropic frame mod $k$} is a tuple in the $\Gb$-orbit of $(\bar a_1,\dots,\bar a_j)$. Since $D_\chi\in\Gb$, this notion does not depend on signs.
\end{definition}

We now construct explicit elements of $G$ that move a primitive vector to a basis vector.

\begin{construction}\label{con:Theta}
Let $L$ be one of $V$, $W$ or $W_2$, with standard basis $(a_r,b_r,\dots,a_g,b_g)$, and let $u\in L$ be primitive. For each $i\ge r$ with $(u_{a_i},u_{b_i})\ne0$, let $d_i=\gcd(u_{a_i},u_{b_i})$, and choose integers $p_i,q_i$ (B\'ezout coefficients) with $p_iu_{a_i}+q_iu_{b_i}=d_i$, normalized so that $(p_i,q_i)=(1,0)$ whenever $u_{b_i}=0<u_{a_i}$. We fix these choices once and for all, for instance by means of the extended Euclidean algorithm, so that $\Theta(u)$ below is uniquely determined by $u$. We put
\[\Xi_i=\begin{pmatrix}p_i&q_i\\-u_{b_i}/d_i&u_{a_i}/d_i\end{pmatrix}.\]
For the remaining indices, we put $d_i=0$ and $\Xi_i=I$. Then $\prod_iJ_i(\Xi_i)$ maps $u$ to $\sum_id_ia_i$. Since $u$ is primitive, the vector $(d_r,\dots,d_g)$ is primitive. Applying the same $2\times2$ construction to the coordinate pairs $(1,j)$ for $j=2,3,\dots,g-r+1$, we obtain $B\in\SL(g-r+1,\Z)$ that reduces $(d_r,\dots,d_g)$ to $(1,0,\dots,0)$. We put
\[\Theta(u)=\Bigl(m_{(r,\dots,g)}(B)\prod_iJ_i(\Xi_i)\Bigr)^{-1}\in\Sp(L).\]
Then $\Theta(u)a_r=u$, and our normalization ensures that $\Theta(a_r)=I$.
\end{construction}

\begin{construction}\label{con:Phi}
Let $r\in\{1,2\}$ with $r<g$, and let $u\in V$ satisfy $u_{b_i}=0$ for $i\le r$. Suppose that $u_{>r}$ is primitive, where $u_{>r}$ denotes $u_W$ for $r=1$ and $u_{W_2}$ for $r=2$. Let $h=\Theta(u_{>r})$, computed in $W_{>r}$, and put
\[\Phi^r_u=U\bigl(0,(-u_{a_1}hb_{r+1},\dots,-u_{a_r}hb_{r+1})\bigr)\,h\in G_r.\]
Then $\Phi^r_ua_{r+1}=u_{>r}+\sum_{j\le r}u_{a_j}\,\omega(ha_{r+1},hb_{r+1})\,a_j=u$. For $r=1$, we have $\Phi^1_u=A(0,-u_{a_1}hb_2,h)$.
\end{construction}

Next, we lift vectors and matrices from $R$ to $\Z$.

\begin{definition}\label{def:lift}
Let $n\ge2$, let $\bar x\in\Um_n(R)$, and let $x=\bar x^\circ$. We define $\tilde x\in\Z^n$ as follows.
\begin{enumerate}[label=(\roman*)]
\item If $\cont(x)=1$, then $\tilde x=x$.
\item If $\cont(x)>1$ and $x_2=\dots=x_n=0$, then $\tilde x=(x_1,k,0,\dots,0)$.
\item Otherwise, $\tilde x=(x_1+km,x_2,\dots,x_n)$, where $m$ is the product of the primes that divide $\gcd(x_2,\dots,x_n)$ but not $kx_1$.
\end{enumerate}
Suppose that $r<g$, and let $\bar u\in R^{2g}$ be such that $\bar u_{b_i}=0$ for $i\le r$ and $\bar u_{>r}$ is unimodular. We put $\tilde u=\sum_{i\le r}\bar u^\circ_{a_i}a_i+(\bar u_{>r})^\sim$. Finally, we define a map $\lift$ from $\Sp(2n,R)$ to $\Sp(2n,\Z)$ by recursion on $n$. Let $\bar g\in\Sp(2n,R)$. The vector $\bar g\bar a_1$ is unimodular, since $\omega(\bar g\bar a_1,\bar g\bar b_1)=1$. Let $\Theta=\Theta((\bar g\bar a_1)^\sim)$. By Proposition~\ref{prop:coords}(i), we can write $\pi(\Theta)^{-1}\bar g=A(\bar c,\bar w,\bar h)$, and we put
\[\lift(\bar g)=\Theta\,A\bigl(\bar c^\circ,\bar w^\circ,\lift(\bar h)\bigr),\]
where $\lift(\bar h)$ is computed in $W$.
\end{definition}

The vector $\tilde x$ is primitive and reduces to $\bar x$. Indeed, this is clear in cases (i) and (ii), since $\gcd(x_1,k)=1$ in case (ii). In case (iii), let $p$ be a prime that divides $\gcd(x_2,\dots,x_n)$. If $p$ divides $x_1$, then $p$ divides neither $k$, since $\bar x$ is unimodular, nor $m$. If $p$ does not divide $x_1$, then $p$ divides $km$. In either case, $p$ does not divide $x_1+km$. In particular, the vector $\tilde u$ satisfies the hypotheses of Construction~\ref{con:Phi}.

\begin{proposition}\label{prop:Witt}
The following hold.
\begin{enumerate}[label=(\roman*)]
\item Let $(v_1,\dots,v_j)$ be an isotropic frame with $j\le\min(g,3)$. Put $A_1=\Theta(v_1)$, and $A_{r+1}=A_r\Phi^r_{u_{r+1}}$ with $u_{r+1}=A_r^{-1}v_{r+1}$. Then $\Theta(v_1,\dots,v_j)=A_j\in G$ is defined and maps $a_i\mapsto v_i$ for $i\le j$. In particular, $G$ acts transitively on the isotropic frames of length $j$.
\item Let $r\in\{1,2\}$ with $r<g$, let $(\bar x_1,\dots,\bar x_r)$ be an isotropic frame mod $k$, and let $A\in G$ satisfy $\pi(A)\bar a_i=\bar x_i$ for $i\le r$. Then $(\bar x_1,\dots,\bar x_r,\bar y)$ is an isotropic frame mod $k$ if and only if $\bar u=\pi(A)^{-1}\bar y$ satisfies $\bar u_{b_i}=0$ for $i\le r$ and $\bar u_{>r}$ is unimodular. In this case, $A\Phi^r_{\tilde u}$ maps $a_i\mapsto Aa_i$ for $i\le r$, and $\bar a_{r+1}$ to $\bar y$ mod $k$.
\item We have $\pi\circ\lift=\mathrm{id}$, $\lift(I)=I$ and $\lift(\Gb_r)\subseteq G_r$. Suppose that $\bar g\bar a_i=\chi_i\bar a_i$ for $i\le r$, where $\chi_i=\pm1$, and $\chi_i=1$ when $k=2$. Then $\tilde g=D_\chi\lift(D_\chi\bar g)$ reduces to $\bar g$ and satisfies $\tilde ga_i=\chi_ia_i$. In particular, $\pi$ is surjective~\cite{NS}, $\pi(G_r)=\Gb_r$, $\pi(H)=\bar H$ and $\pi(K)=\bar K$.
\end{enumerate}
\end{proposition}
\begin{proof}
(i) We argue by induction on $r$. Suppose that $A_ra_i=v_i$ for $i\le r$. By \eqref{eq:extract}, we have $(u_{r+1})_{b_i}=\omega(a_i,u_{r+1})=\omega(v_i,v_{r+1})=0$ for $i\le r$. Since $(a_1,\dots,a_r,u_{r+1})$ is part of a basis, the vector $(u_{r+1})_{>r}$ is primitive. Hence, $\Phi^r_{u_{r+1}}$ is defined, fixes $a_1,\dots,a_r$, and maps $a_{r+1}\mapsto u_{r+1}$. It follows that $A_{r+1}a_i=v_i$ for $i\le r+1$.

(ii) Suppose that the extended tuple equals $\bar g(\bar a_1,\dots,\bar a_{r+1})$ for some $\bar g\in\Gb$. Then $\pi(A)^{-1}\bar g$ fixes $\bar a_1,\dots,\bar a_r$, and so by Proposition~\ref{prop:coords}(i) it equals $U(M,w)\bar h$. Hence, $\bar u=\bar h\bar a_{r+1}+\sum_j\omega(w_j,\bar h\bar a_{r+1})\bar a_j$, which has the stated form. Conversely, if $\bar u$ has the stated form, then Construction~\ref{con:Phi} applies to $\tilde u$, and $A\Phi^r_{\tilde u}$ has the stated properties.

(iii) We argue by induction on $n$. By the induction hypothesis, $\pi(\lift(\bar g))=\pi(\Theta)A(\bar c,\bar w,\bar h)=\bar g$. Suppose now that $\bar g$ fixes $\bar a_1$. Then $(\bar g\bar a_1)^\sim=a_1$ and $\Theta=I$, and so $\lift(\bar g)=A(\bar c^\circ,\bar w^\circ,\lift(\bar h))$ fixes $a_1$. If $\bar g$ also fixes $\bar a_2,\dots,\bar a_r$, then so does $\bar h$, and by induction $\lift(\bar h)$ fixes $a_2,\dots,a_r$. Furthermore, for $2\le i\le r$, we have $\bar g\bar a_i=\bar h\bar a_i+\omega(\bar w,\bar h\bar a_i)\bar a_1$, and so $\omega(\bar w,\bar a_i)=-\bar w_{b_i}=0$ in $R$. Consequently, the standard representative of $\bar w$ satisfies $(\bar w^\circ)_{b_i}=0$, that is, $\omega(\bar w^\circ,a_i)=0$, from which it follows that $A(\bar c^\circ,\bar w^\circ,\lift(\bar h))a_i=a_i$. In particular, $\lift(I)=I$. The remaining assertions follow, since $D_\chi\bar g\in\Gb_r$.
\end{proof}

\subsection{The quotient complex}\label{sec:quotient}
From now on, we assume that $g\ge2$, and we put $X=\PF(V)$ and $\vs=(a_1^\pm,a_2^\pm)$. A set $\{v_1^\pm,\dots,v_j^\pm\}$ of $j$ distinct lines is a simplex of $X$ if and only if $(v_1,\dots,v_j)$ is an isotropic frame, for any ordering and any choice of signs. By Theorem~\ref{thm:conn-main}, $X$ is connected for $g\ge2$, and simply connected for $g\ge3$.

\begin{definition}\label{def:Y}
Let $\cL=\Um_{2g}(R)/\{\pm1\}$ be the set of lines mod $k$. For $\ell\in\cL$, let $\bar x_\ell\in\ell$ be the element whose standard representative is lexicographically smaller, and order $\cL$ by $\ell<\ell'$ if $\bar x^\circ_\ell<\bar x^\circ_{\ell'}$. Let $Y=Y_g(k)$ be the simplicial complex on $\cL$ in which $\{\ell_1,\dots,\ell_j\}$ is a simplex if $(\bar x_{\ell_1},\dots,\bar x_{\ell_j})$ is an isotropic frame mod $k$. We denote by $\cE$ and $\cS$ the sets of edges and $2$-simplices of $Y$. By Proposition~\ref{prop:Witt}(ii), the simplices of $Y$ are determined by congruences mod $k$.
\end{definition}

\begin{theorem}\label{thm:quotient}
Let $J_n(k)=k^n\prod_{p\mid k}(1-p^{-n})$ be Jordan's totient function, and put $s_k=1$ for $k=2$ and $s_k=2$ for $k\ge3$. Then the following hold.
\begin{enumerate}[label=(\roman*)]
\item For $j\le\min(g,3)$, the map $\{v_1^\pm,\dots,v_j^\pm\}\mapsto\{\bar v_1^\pm,\dots,\bar v_j^\pm\}$ induces a bijection from the set of $\Gamma$-orbits of $(j-1)$-simplices of $X$ onto the set of $(j-1)$-simplices of $Y$. Similarly, the map $(v_1^\pm,v_2^\pm)\mapsto(\bar v_1^\pm,\bar v_2^\pm)$ induces a bijection from the set of $\Gamma$-orbits of oriented edges of $X$ onto the set of oriented edges of $Y$.
\item An element of $\Gamma$ that maps a simplex of $X$ to itself fixes its vertices. In particular, $\Gamma$ acts on $X$ without inversions.
\item We have $|\cL|=J_{2g}(k)/s_k$ and $|\cE|=kJ_{2g}(k)J_{2g-2}(k)/(2s_k^2)$, and for $g\ge3$ we have $|\cS|=k^3J_{2g}(k)J_{2g-2}(k)J_{2g-4}(k)/(6s_k^3)$.
\end{enumerate}
\end{theorem}
\begin{proof}
(i) Let $\sigma_j=\{a_1^\pm,\dots,a_j^\pm\}$ and $S_j=\Stab_G(\sigma_j)$. By Proposition~\ref{prop:Witt}(i), the map $A\mapsto A\sigma_j$ identifies $G/S_j$ with the set of $(j-1)$-simplices of $X$, and the map $A\mapsto A\vs$ identifies $G/K$ with the set of oriented edges. Since $\Gamma=\ker\pi$ is normal in $G$, we have $\Gamma AS_j=\pi^{-1}(\pi(A)\pi(S_j))$. Hence, the $\Gamma$-orbits of $(j-1)$-simplices correspond to the cosets in $\Gb/\pi(S_j)$, and similarly the $\Gamma$-orbits of oriented edges correspond to the cosets in $\Gb/\pi(K)=\Gb/\bar K$. We claim that $\pi(S_j)$ is the stabilizer in $\Gb$ of $\bar\sigma_j=\{\bar a_1^\pm,\dots,\bar a_j^\pm\}$. Indeed, let $\bar g\in\Gb$ stabilize $\bar\sigma_j$. Then $\bar g\bar a_i=\chi_i\bar a_{\varpi(i)}$ for some permutation $\varpi$ and signs $\chi_i$. By Proposition~\ref{prop:Witt}(iii), $P_\varpi^{-1}\bar g$ lifts to an element of $G$ that maps $a_i\mapsto\pm a_i$, and our claim follows. Thus, the $\Gamma$-orbits of $(j-1)$-simplices correspond to the orbit $\Gb\bar\sigma_j$, which is precisely the set of $(j-1)$-simplices of $Y$.

(ii) Suppose that $\gamma\in\Gamma$ maps a simplex $\{v_1^\pm,\dots,v_j^\pm\}$ to itself, so that $\gamma v_i=\pm v_{\varpi(i)}$ for some permutation $\varpi$. Since $\gamma\equiv I$, we have $\bar v_i^\pm=\bar v_{\varpi(i)}^\pm$. These lines are distinct, being images of the $\bar a_i^\pm$ under an element of $\Gb$, and so $\varpi=\mathrm{id}$.

(iii) By the Chinese remainder theorem, $\bar x\in R^n$ is unimodular if and only if, for each prime $p$ that divides $k$, not all coordinates of $\bar x$ are divisible by $p$. Hence, $|\Um_n(R)|=J_n(k)$. A line mod $k$ has $s_k$ elements, because for $k\ge3$ the equality $2\bar x=0$ would force $k/\gcd(k,2)\ge2$ to divide all coordinates of $\bar x$. By Proposition~\ref{prop:Witt}(ii), an isotropic frame mod $k$ of length $r<g$ has exactly $k^rJ_{2g-2r}(k)$ extensions to an isotropic frame mod $k$ of length $r+1$, since the $\bar a_i$-coordinates of $\bar u$ for $i\le r$ are arbitrary and $\bar u_{>r}$ is unimodular. Counting ordered frames and dividing by $s_k^jj!$ yields the stated formulas.
\end{proof}

\begin{remark}\label{rem:regular}
Let $p$ be a prime. By Witt's theorem, an isotropic frame mod $p$ is the same as a linearly independent isotropic tuple in $\F_p^{2g}$. Hence, $Y_g(p)$ is the complex $\mathrm{IB}_g(\F_p)$ of lax isotropic bases of~\cite{BMP}, whose vertices are the $\pm$-vectors $\{\bar x,-\bar x\}$ of $\F_p^{2g}$.
\end{remark}

\subsection{The vertex group and the edge group}\label{sec:stab}
Let $\Zk=\{\pm I\}$ if $k=2$ and $\Zk=\{I\}$ if $k\ge3$, and put $\zeta=-I$. Let $H(k)=H\cap\Gamma$ and $K(k)=K\cap\Gamma$. We will see in Propositions~\ref{prop:tree}(iii) and~\ref{prop:edgedata}(iv) that, up to conjugacy, these are the stabilizers in $\Gamma$ of the vertices and edges of $X$. Let $C=A(k,0,1)$, and for $\nu$ in the ordered basis $(a_2,b_2,\dots,a_g,b_g)$ of $W$, let $\xi_\nu=A(0,k\nu,1)$. For $c\in k\Z$ and $w=k\sum_\nu n_\nu\nu\in kW$, we put
\[\NF(c,w)=C^{n_0}\prod_\nu\xi_\nu^{n_\nu},\qquad\text{where }n_0=\frac ck-k\sum_{\nu<\nu'}n_\nu n_{\nu'}\,\omega(\nu,\nu'),\]
and the product and the sum are taken in the order of the basis. Iterating \eqref{eq:Amult} shows that $\NF(c,w)=A(c,w,1)$.

\begin{proposition}[The vertex group]\label{prop:H1pres}
The following hold.
\begin{enumerate}[label=(\roman*)]
\item We have
\begin{align*}H(k)&=\{zA(c,w,h)\mid z\in \Zk,\ c\in k\Z,\ w\in kW,\ h\in\Sp(W)[k]\}\\&=\Zk\times\bigl(\His_{2g-1}(k)\rtimes\Sp(W)[k]\bigr),\end{align*}
where $\His_{2g-1}(k)=\{A(c,w,1)\mid c\in k\Z,\ w\in kW\}$, the integral Heisenberg lattice. Each element of $H(k)$ can be written uniquely as $z\,\NF(c,w)\,h$.
\item The group $\His_{2g-1}(k)$ is a lattice in the $(2g-1)$-dimensional Heisenberg group, with presentation
\[\His_{2g-1}(k)=\bigl\langle C,\xi_\nu\bigm|C\text{ central},\ [\xi_{a_i},\xi_{b_i}]=C^{2k}\ (i\ge2),\ [\xi_\nu,\xi_{\nu'}]=1\text{ otherwise}\bigr\rangle,\]
and $h\in\Sp(W)[k]$ acts by $hCh^{-1}=C$ and $h\xi_\nu h^{-1}=\NF(0,kh\nu)$.
\item Let $\Gamma_{g-1}(k)=\langle Q_j,\ \mathrm{Ltr}\mid\bS\rangle$ be any relative presentation, and let $\bY$ consist of $\mathrm{Ltr}$ and generating sets of the $Q_j$. Then
\begin{multline*}
H(k)=\bigl\langle Q_j,\ \zeta,\ C,\ \xi_\nu,\ \mathrm{Ltr}\bigm|\text{the relations in (ii)},\ \bS,\ \zeta^2=1,\ \zeta\text{ central},\\ y\xi_\nu y^{-1}=\NF(0,ky\nu),\ yC=Cy\ (y\in\bY)\bigr\rangle,
\end{multline*}
where $\zeta$ and its relations occur only for $k=2$.
\end{enumerate}
\end{proposition}
\begin{proof}
(i) By Proposition~\ref{prop:coords}(i), every element of $H$ has the form $zA(c,w,h)$ with $z=\pm I$. Such an element reduces to $I$ mod $k$ only if $za_1\equiv a_1$, that is, only if $z\in \Zk$. In this case, it reduces to $I$ if and only if $A(c,w,h)b_1=b_1+w+ca_1\equiv b_1$, and $A(c,w,h)z'=hz'+\omega(w,hz')a_1\equiv z'$ for all $z'\in W$. This is equivalent to $c\equiv0$, $w\equiv0$ and $h\equiv I$. The decomposition now follows from \eqref{eq:Amult}.

(ii) By \eqref{eq:Ncomm}, the element $C$ is central and $[\xi_\nu,\xi_{\nu'}]=C^{2k\omega(\nu,\nu')}$. Using these relations, we can rewrite every word in $C$ and the $\xi_\nu$ in the form $C^t\prod_\nu\xi_\nu^{n_\nu}$. Since the element $A(c,w,1)$ determines $(c,w)$, this normal form is unique in $\His_{2g-1}(k)$, and so the relations suffice. The formula for the action follows from \eqref{eq:Aconj}.

(iii) This follows from (i), (ii) and Lemma~\ref{lem:ext}, applied to the split extension in (i).
\end{proof}

Let $\rho\in\Sp(W)$ be the element that negates $a_2$ and $b_2$ and fixes $W_2$. For $\nu\in W_2$, let $\sigma_\nu\in\Sp(W)[k]$ be the element that fixes $a_2$, sends $b_2\mapsto b_2+k\nu$, and sends $z\mapsto z+k\,\omega(\nu,z)a_2$ for $z\in W_2$.

\begin{proposition}[The edge group]\label{prop:H2gens}
We have $K(k)=\cU(k)\rtimes\bigl(\Zk^2\times\Sp(W_2)[k]\bigr)$, where
\[\cU(k)=\{U(M,w)\mid M\in M_2(k\Z),\ w\in(kW_2)^2\}\]
is nilpotent of class at most $2$, and $\Zk^2$ consists of the $D_\chi$ with $\chi\in\{\pm1\}^2$ if $k=2$, and $\chi=(1,1)$ if $k\ge3$. Let $\bZ$ be a generating set of $\Sp(W_2)[k]\cong\Gamma_{g-2}(k)$, which is empty for $g=2$. Then $K(k)$ is generated by the set $\fg$ consisting of $C$, $\tau_{k,a_2}$, $\xi_{a_2}$, the elements $\xi_\nu$ and $\sigma_\nu$ for $\nu\in(a_3,b_3,\dots,a_g,b_g)$, the elements of $\bZ$, and, if $k=2$, the elements $\rho$ and $\zeta\cdot(-1_W)$. Moreover, conjugation by $P_{12}$ exchanges $C$ with $\tau_{k,a_2}$, $\xi_\nu$ with $\sigma_\nu$, and $\rho$ with $\zeta\cdot(-1_W)$, and it fixes $\xi_{a_2}$ and $\Sp(W_2)$. In particular, for $g=2$ we have $K(k)\cong\Sym_2(k\Z)\rtimes \Zk^2$.
\end{proposition}
\begin{proof}
Arguing as in the proof of Proposition~\ref{prop:H1pres}(i), we see that $K(k)$ consists of the elements $D_\chi U(M,w)h$ with $D_\chi\in \Zk^2$, $M\equiv0$, $w\equiv0$ and $h\in\Sp(W_2)[k]$. The map $D_\chi U(M,w)h\mapsto(\chi,h)$ is a surjection onto $\Zk^2\times\Sp(W_2)[k]$ with kernel $\cU(k)$, and it has the section $(\chi,h)\mapsto D_\chi h$. This gives the semidirect product decomposition. By Proposition~\ref{prop:coords}(ii), the map $U(M,w)\mapsto w$ is a homomorphism onto $(kW_2)^2$, since we may take $M_{12}=\omega(w_1,w_2)$ and all other entries equal to $0$. Its kernel consists of the $U(M,0)$ with $M\in\Sym_2(k\Z)$, which is central and free abelian on
\[U\bigl(\bigl(\begin{smallmatrix}k&0\\0&0\end{smallmatrix}\bigr),0\bigr),\quad U\bigl(\bigl(\begin{smallmatrix}0&0\\0&k\end{smallmatrix}\bigr),0\bigr)\quad\text{and}\quad U\bigl(\bigl(\begin{smallmatrix}0&k\\k&0\end{smallmatrix}\bigr),0\bigr).\]
Comparing the images of the basis vectors, we see that these three elements are $C$, $\tau_{k,a_2}$ and $\xi_{a_2}$. Similarly, the lifts $U(0,(k\nu,0))$ and $U(0,(0,k\nu))$ of a basis of $(kW_2)^2$ are $\xi_\nu$ and $\sigma_\nu$, and we have $D_{(1,-1)}=\rho$ and $D_{(-1,1)}=\zeta\cdot(-1_W)$. Finally, $P_{12}$ exchanges the indices $1$ and $2$, and so it exchanges these elements as stated.
\end{proof}

\section{Brown's data, edge relations and the presentation for \texorpdfstring{$g\ge3$}{g>=3}}\label{sec:stabilizers}

\subsection{Brown's data}\label{sec:tree}
Let $\ell_0=\bar a_1^\pm$, so that $\bar x_{\ell_0}=\bar a_1$. For $\ell\in\cL$, let $\mathrm{dist}(\ell_0,\ell)$ be the distance from $\ell_0$ to $\ell$ in the $1$-skeleton of $Y$. For $\ell\ne\ell_0$, let $\mathrm{par}(\ell)$ be the smallest neighbor $\ell'$ of $\ell$ with $\mathrm{dist}(\ell_0,\ell')=\mathrm{dist}(\ell_0,\ell)-1$, and let $T_Y$ be the spanning tree of the $1$-skeleton of $Y$ whose edges are the pairs $\{\mathrm{par}(\ell),\ell\}$. The $1$-skeleton of $Y$ is connected, since $X$ is connected and the map $X\to Y$ is surjective on vertices and edges.

\begin{construction}\label{con:tree}
Put $E_{\ell_0}=I$. If $\ell'$ has parent $\ell$, let $\bar u=\pi(E_\ell)\bar x_{\ell'}$ and $E_{\ell'}=P_{12}(\Phi^1_{\tilde u})^{-1}E_\ell$. Let $v_\ell=(E_\ell^{-1}a_1)^\pm$ and $V_T=\{v_\ell\mid\ell\in\cL\}$, and let $T$ be the graph with vertex set $V_T$ and edges $\{v_{\mathrm{par}(\ell)},v_\ell\}$.
\end{construction}

\begin{proposition}\label{prop:tree}
The following hold.
\begin{enumerate}[label=(\roman*)]
\item For each $\ell\in\cL$, the element $E_\ell\in G$ is well defined, and $\pi(E_\ell)^{-1}\bar a_1=\bar x_\ell$.
\item The graph $T$ is a tree of representatives, and it maps isomorphically onto $T_Y$.
\item For each $\ell\in\cL$, we have $\Gamma_{v_\ell}=E_\ell^{-1}H(k)E_\ell$.
\end{enumerate}
\end{proposition}
\begin{proof}
(i) We argue by induction along $T_Y$. Suppose that $\ell'$ has parent $\ell$. By Proposition~\ref{prop:Witt}(ii) applied with $A=E_\ell^{-1}$, we have $\bar u_{b_1}=0$, and $\bar u_W$ is unimodular. Hence, $\Phi^1_{\tilde u}$ is defined, and $E_{\ell'}^{-1}a_1=E_\ell^{-1}\Phi^1_{\tilde u}a_2=E_\ell^{-1}\tilde u\equiv\bar x_{\ell'}$.

(ii) The pair $\{v_\ell,v_{\ell'}\}=E_\ell^{-1}\Phi^1_{\tilde u}\{a_1^\pm,a_2^\pm\}$ is an edge of $X$, and by (i) the $v_\ell$ lie over distinct lines mod $k$. The rest follows from Theorem~\ref{thm:quotient}(i).

(iii) This holds because $\Gamma$ is normal in $G$.
\end{proof}

Let $\cE^+$ consist of the tree edges $(\mathrm{par}(\ell),\ell)$ together with the pairs $(\ell,\ell')$ with $\ell<\ell'$ that span an edge of $Y$ outside $T_Y$. By Theorem~\ref{thm:quotient}(i), this defines a $\Gamma$-invariant orientation of the edges of $X$.

\begin{construction}\label{con:edge}
For $\varepsilon=(\ell,\ell')\in\cE^+$, let $\bar u=\pi(E_\ell)\bar x_{\ell'}$ and put
\begin{gather*}\Phi_\varepsilon=\Phi^1_{\tilde u},\quad F_\varepsilon=E_\ell^{-1}\Phi_\varepsilon,\quad e_\varepsilon=F_\varepsilon\vs,\\ \lambda_\varepsilon=\lift\bigl(\pi(P_{12}\Phi_\varepsilon^{-1}E_\ell E_{\ell'}^{-1})\bigr)\quad\text{and}\quad g_\varepsilon=F_\varepsilon P_{12}\lambda_\varepsilon E_{\ell'}.\end{gather*}
In coordinates, we write
\[\Phi_\varepsilon=A(0,-\alpha_\varepsilon h_\varepsilon b_2,h_\varepsilon)\quad\text{and}\quad\lambda_\varepsilon=A(c_\varepsilon,w_\varepsilon,\mu_\varepsilon),\]
where $\alpha_\varepsilon=\tilde u_{a_1}$ and $h_\varepsilon=\Theta(\tilde u_W)$.
\end{construction}

\begin{proposition}\label{prop:edgedata}
Let $\varepsilon=(\ell,\ell')\in\cE^+$. Then the following hold.
\begin{enumerate}[label=(\roman*)]
\item The edge $e_\varepsilon$ lies over $\varepsilon$, and $o(e_\varepsilon)=v_\ell$. Moreover, $\pi(F_\varepsilon)\bar a_2=\bar x_{\ell'}$, $\lambda_\varepsilon\in G_1$, $g_\varepsilon\in\Gamma$ and $t(e_\varepsilon)=g_\varepsilon v_{\ell'}$.
\item If $\varepsilon\in T_Y$, then $e_\varepsilon$ is an edge of $T$ and $g_\varepsilon=1$.
\item The set $E^+=\{e_\varepsilon\mid\varepsilon\in\cE^+\}$ is a set of representatives of the positive edges, and $w(e_\varepsilon)=v_{\ell'}$ and $g_{e_\varepsilon}=g_\varepsilon$.
\item We have $\Gamma_{e_\varepsilon}=F_\varepsilon K(k)F_\varepsilon^{-1}$. Moreover, for $x=F_\varepsilon aF_\varepsilon^{-1}$ with $a\in K(k)$, we have
\[x=E_\ell^{-1}\bigl(\Phi_\varepsilon a\Phi_\varepsilon^{-1}\bigr)E_\ell\quad\text{and}\quad g_\varepsilon^{-1}xg_\varepsilon=E_{\ell'}^{-1}\bigl(\lambda_\varepsilon^{-1}P_{12}aP_{12}\lambda_\varepsilon\bigr)E_{\ell'},\]
where both bracketed elements lie in $H(k)$.
\end{enumerate}
\end{proposition}
\begin{proof}
(i) Since $\Phi_\varepsilon\in G_1$, we have $o(e_\varepsilon)=E_\ell^{-1}a_1^\pm=v_\ell$, and $\pi(F_\varepsilon)\bar a_2=\pi(E_\ell)^{-1}\bar u=\bar x_{\ell'}$. By Proposition~\ref{prop:tree}(i), we have
\[\pi(P_{12}\Phi_\varepsilon^{-1}E_\ell E_{\ell'}^{-1})\bar a_1=\pi(P_{12}\Phi_\varepsilon^{-1})\bar u=\bar a_1,\]
and so $\lambda_\varepsilon\in G_1$ by Proposition~\ref{prop:Witt}(iii). It follows that $\pi(g_\varepsilon)=I$. Finally, $g_\varepsilon v_{\ell'}=F_\varepsilon P_{12}\lambda_\varepsilon a_1^\pm=F_\varepsilon a_2^\pm=t(e_\varepsilon)$.

(ii) For a tree edge, we have $E_{\ell'}=P_{12}\Phi_\varepsilon^{-1}E_\ell$. Hence, $\lambda_\varepsilon=\lift(I)=I$, and so $g_\varepsilon=I$.

(iii) This follows from (i), (ii) and Theorem~\ref{thm:quotient}(i).

(iv) The first claim holds because $\Gamma$ is normal in $G$. The two formulas follow directly from the definitions, and $P_{12}aP_{12}\in K(k)\subseteq H(k)$.
\end{proof}

For $\ell\in\cL$, let $H_\ell$ be a copy of $H(k)$, and denote by $[h]_\ell$ the copy of $h\in H(k)$. By Proposition~\ref{prop:tree}(iii), the map $[h]_\ell\mapsto E_\ell^{-1}hE_\ell$ identifies $H_\ell$ with $\Gamma_{v_\ell}$. For $\varepsilon\in\cE^+$, let $t_\varepsilon$ be a letter, where $t_\varepsilon=1$ for $\varepsilon\in T_Y$. By Proposition~\ref{prop:edgedata}(iv), Brown's edge relation for $F_\varepsilon aF_\varepsilon^{-1}$ reads
\begin{equation}\label{eq:Erel}
t_\varepsilon^{-1}\,\bigl[\Phi_\varepsilon a\Phi_\varepsilon^{-1}\bigr]_\ell\,t_\varepsilon=\bigl[\lambda_\varepsilon^{-1}P_{12}aP_{12}\lambda_\varepsilon\bigr]_{\ell'}.
\end{equation}

\subsection{The edge relations}
We now compute both sides of \eqref{eq:Erel} in closed form for the generators $a\in\fg$ of Proposition~\ref{prop:H2gens}.

\begin{proposition}[Edge relations]\label{prop:Egeneral}
Let $\varepsilon=(\ell,\ell')\in\cE^+$. For simplicity, we drop the subscript $\varepsilon$ and write $t=t_\varepsilon$. Put $u=ha_2$, $v=\mu^{-1}a_2$, $\beta=w_{b_2}$, $x=-\alpha hb_2$ and $x'=-\mu^{-1}w$, and for $h'\in\Sp(W)[k]$ let
\[\kappa(h')=\lambda^{-1}h'\lambda=A\bigl(-\omega(x',\tilde hx'),\ x'-\tilde hx',\ \tilde h\bigr),\qquad\text{where }\tilde h=\mu^{-1}h'\mu.\]
Then the relations \eqref{eq:Erel} for $a=C$, $\tau_{k,a_2}$, $\xi_{a_2}$, $\rho$, $\zeta\cdot(-1_W)$, $\xi_\nu$, $\sigma_\nu$ and $z\in\bZ$ are, in this order, the following.
\begin{align*}
t^{-1}[C]_\ell\,t&=\bigl[A(k\beta^2,k\beta v,\tau_{k,v})\bigr]_{\ell'},\tag{E1}\\
t^{-1}\bigl[A(k\alpha^2,k\alpha u,\tau_{k,u})\bigr]_\ell\,t&=[C]_{\ell'},\tag{E2}\\
t^{-1}\bigl[A(2k\alpha,ku,1)\bigr]_\ell\,t&=\bigl[A(2k\beta,kv,1)\bigr]_{\ell'},\tag{E3}\\
t^{-1}\bigl[A(0,2x,h\rho h^{-1})\bigr]_\ell\,t&=\bigl[\zeta A(0,2x',-1_W)\bigr]_{\ell'},\tag{E4}\\
t^{-1}\bigl[\zeta A(0,2x,-1_W)\bigr]_\ell\,t&=\bigl[\kappa(\rho)\bigr]_{\ell'},\tag{E5}\\
t^{-1}\bigl[A(0,kh\nu,1)\bigr]_\ell\,t&=\bigl[\kappa(\sigma_\nu)\bigr]_{\ell'},\tag{E6}\\
t^{-1}\bigl[A(0,k\alpha h\nu,h\sigma_\nu h^{-1})\bigr]_\ell\,t&=\bigl[A(-2k\,\omega(w,\nu),k\mu^{-1}\nu,1)\bigr]_{\ell'},\tag{E7}\\
t^{-1}\bigl[hzh^{-1}\bigr]_\ell\,t&=\bigl[\kappa(z)\bigr]_{\ell'}.\tag{E8}
\end{align*}
Here (E4) and (E5) occur only for $k=2$, and (E6)--(E8) occur only for $g\ge3$. For $g=2$, we have $\rho=-1_W$ and $\kappa(\rho)=A(0,2x',-1_W)$, and so the relations (E1)--(E5) are in closed form.
\end{proposition}
\begin{proof}
By \eqref{eq:Aconj}, conjugation by $A(c,y,g')$ does not depend on $c$. Moreover, for $c'\in\Z$, $w'\in W$ and $h'\in\Sp(W)$, we have
\begin{gather*}
A(c,y,g')A(c',w',1)A(c,y,g')^{-1}=A\bigl(c'+2\omega(y,g'w'),g'w',1\bigr)\quad\text{and}\\
A(c,y,g')\,h'\,A(c,y,g')^{-1}=A\bigl(-\omega(y,\hat hy),y-\hat hy,\hat h\bigr),\quad\text{where }\hat h=g'h'g'^{-1}.
\end{gather*}
For $h'=\tau_{k,a_2}$, the second formula becomes $A\bigl(k\omega(y,g'a_2)^2,k\omega(y,g'a_2)g'a_2,\tau_{k,g'a_2}\bigr)$, and for $h'=-1_W$ it becomes $A(0,2y,-1_W)$. We have $\Phi=A(0,x,h)$ and $\lambda^{-1}=A(-c,x',\mu^{-1})$. By \eqref{eq:extract}, we also have $\omega(x,u)=\alpha$, $\omega(x',v)=\beta$, and $\omega(x,h\nu)=0$ for $\nu\in W_2$. We first compute the right sides. After replacing $a$ by $P_{12}aP_{12}$ as in Proposition~\ref{prop:H2gens}, they follow from the first formula and the special cases of the second formula above. We now compute the left sides. The element $\hat hx=-\alpha hh'b_2$ equals $-x$ for $h'=\rho$, equals $x-k\alpha h\nu$ for $h'=\sigma_\nu$, since $\omega(x,h\nu)=0$, and equals $x$ for $h'\in\Sp(W_2)$. This gives the left sides of (E4), (E7) and (E8), and the remaining left sides are the special cases above.
\end{proof}

\subsection{Tracing closed paths}\label{sec:oracle}
We now give an explicit formula for Brown's relator of a closed edge path in $X$.

\begin{construction}\label{con:trace}
Let $A_1,\dots,A_n\in G$ be such that the oriented edges $\eta_i=A_i\vs$ form an edge path starting in $V_T$. We define elements $\gamma_i\in G$ and $\hat g_i$ for $i=1,\dots,n$ by induction on $i$, with $\gamma_0=I$. Given $\gamma_{i-1}$, let $A=\gamma_{i-1}^{-1}A_i$, $m=(\pi(A)\bar a_1)^\pm$ and $m'=(\pi(A)\bar a_2)^\pm$.

\emph{Case 1.} Suppose that $\varepsilon=(m,m')\in\cE^+$. Lift $\pi(A)^{-1}\pi(F_\varepsilon)\in\bar K$ to $q\in K$ by Proposition~\ref{prop:Witt}(iii), and put $\gamma'=AqF_\varepsilon^{-1}$, $h_i=\gamma'$, $g_i=\gamma'g_\varepsilon$ and $\hat g_i=[E_mh_iE_m^{-1}]_m\,t_\varepsilon$.

\emph{Case 2.} Otherwise, we have $\varepsilon=(m',m)\in\cE^+$. Lift $\pi(AP_{12})^{-1}\pi(F_\varepsilon)$ to $q\in K$, and put $\gamma'=AP_{12}qF_\varepsilon^{-1}$, $h_i=\gamma'g_\varepsilon$, $g_i=\gamma'$ and $\hat g_i=[E_mh_iE_m^{-1}]_m\,t_\varepsilon^{-1}$.

In both cases, we put $\gamma_i=\gamma_{i-1}g_i$. If the path is closed and starts at $v_\ell$, its \emph{relator} is $\hat g_1\cdots\hat g_n\,[E_\ell\gamma_nE_\ell^{-1}]_\ell^{-1}$.
\end{construction}

\begin{proposition}\label{prop:trace}
In Construction~\ref{con:trace}, we have $\gamma'\in\Gamma$ and $h_i\in\Gamma_{v_m}$, the element $g_i$ is Brown's associated element of $\gamma_{i-1}^{-1}\eta_i$, and $t(\eta_i)=\gamma_iv_{m_i}$, where $m_i$ is the line mod $k$ of $t(\eta_i)$. Consequently, the relator of a closed path is Brown's relator $r_\alpha$ under the identifications $H_m=\Gamma_{v_m}$ and $t_\varepsilon=\hat g_{e_\varepsilon}$.
\end{proposition}
\begin{proof}
We argue by induction on $i$. By the last claim for $i-1$, the edge $\gamma_{i-1}^{-1}\eta_i$ starts in $V_T$ over the line $m$, and hence it starts at $v_m$. First, consider Case 1. We have $\pi(F_\varepsilon)\bar a_1=\bar x_m=\pm\pi(A)\bar a_1$ and $\pi(F_\varepsilon)\bar a_2=\pm\pi(A)\bar a_2$. Hence, $\pi(A)^{-1}\pi(F_\varepsilon)\in\bar K$, and so $\pi(\gamma')=I$. Since $q\vs=\vs$, we have $\gamma_{i-1}^{-1}\eta_i=A\vs=\gamma'e_\varepsilon$. This edge starts at $\gamma'v_m$, and so $\gamma'\in\Gamma_{v_m}$. Thus, the edge has the first of Brown's forms, with associated element $\gamma'g_\varepsilon$, and it ends at $\gamma'g_\varepsilon v_{m'}$. Next, consider Case 2. The same argument applied to $AP_{12}$ gives $\gamma_{i-1}^{-1}\eta_i=\gamma'\bar e_\varepsilon=(\gamma'g_\varepsilon)g_\varepsilon^{-1}\bar e_\varepsilon$. Thus, the edge has the second of Brown's forms, with $h=\gamma'g_\varepsilon\in\Gamma_{v_m}$ and associated element $\gamma'$, and it ends at $\gamma'v_{m'}$. In both cases, we have $t(\eta_i)=\gamma_iv_{m'}$, and $m'=m_i$ since $\Gamma$ acts trivially on lines mod $k$. This completes the proof.
\end{proof}

\subsection{A presentation of \texorpdfstring{$\Gamma_g(k)$}{Gamma g(k)} for \texorpdfstring{$g\ge3$}{g>=3}}\label{sec:higher2}

We now prove Theorem~\ref{thm:introA}. Throughout this subsection, we assume that $g\ge3$, so that $X$ is simply connected by Theorem~\ref{thm:conn-main}. We first describe a set of representatives of the $2$-simplices of $X$ modulo $\Gamma$.

\begin{construction}\label{con:cells}
Let $s=\{\ell_1<\ell_2<\ell_3\}\in\cS$ and $E=E_{\ell_1}$. Let $\Psi_1=\Phi^1_{\tilde u_2}$, where $\bar u_2=\pi(E)\bar x_{\ell_2}$, and let $\Psi_s=\Psi_1\Phi^2_{\tilde u_3}$, where $\bar u_3=\pi(\Psi_1^{-1}E)\bar x_{\ell_3}$. Let $r_s$ be the relator of the closed path traced by the matrices $E^{-1}\Psi_sP_{123}^{\,i-1}$ for $i=1,2,3$.
\end{construction}

\begin{theorem}\label{thm:main}
Let $g\ge3$ and $k\ge2$, and let $\bZ$ be a generating set of $\Gamma_{g-2}(k)$. Then
\[\Gamma_g(k)\cong\bigl\langle H_\ell\ (\ell\in\cL),\ t_\varepsilon\ (\varepsilon\in\cE^+\setminus T_Y)\bigm|(\mathrm E),\ r_s\ (s\in\cS)\bigr\rangle,\]
where each $H_\ell$ is a copy of $H(k)$, we put $t_\varepsilon=1$ for $\varepsilon\in T_Y$, (E) denotes the relations (E1)--(E8) of Proposition~\ref{prop:Egeneral} for all $\varepsilon\in\cE^+$, and the $r_s$ are the relators of Construction~\ref{con:cells}. The isomorphism is given by $[h]_\ell\mapsto E_\ell^{-1}hE_\ell$ and $t_\varepsilon\mapsto g_\varepsilon$. The presentation has $|\cL|$ factors, $|\cE|-|\cL|+1$ letters, $|\cE|\,|\fg|$ relations (E) with $|\fg|=4g-5+|\bZ|+2\delta_{k,2}$, and $|\cS|$ relators $r_s$.
\end{theorem}
\begin{proof}
We apply Theorem~\ref{thm:Brown}(ii) to the action of $\Gamma$ on $X$. By Theorem~\ref{thm:conn-main}, $X$ is simply connected, and by Theorem~\ref{thm:quotient}(ii), $\Gamma$ acts on $X$ without inversions. We first verify that our choices provide Brown's data. The orientation is given by $\cE^+$, the tree of representatives is $T$ by Proposition~\ref{prop:tree}, and the set $E^+$, the vertices $w(e_\varepsilon)$ and the elements $g_\varepsilon$ are given by Proposition~\ref{prop:edgedata}. By Propositions~\ref{prop:edgedata}(iv) and~\ref{prop:H2gens}, the elements $F_\varepsilon aF_\varepsilon^{-1}$ with $a\in\fg$ generate $\Gamma_{e_\varepsilon}$, and by Proposition~\ref{prop:Egeneral} their edge relations are the relations (E).

It remains to describe the $2$-cells. Let $s\in\cS$. Applying Proposition~\ref{prop:Witt}(ii) with $r=1$, and then with $r=2<g$, we see that $\Psi_s$ is defined, fixes $a_1$, and satisfies $\pi(E^{-1}\Psi_s)\bar a_i=\bar x_{\ell_i}$ for $i=1,2,3$. Hence, the simplex $\Delta_s=E^{-1}\Psi_s\{a_1^\pm,a_2^\pm,a_3^\pm\}$ lies over $s$. Since $P_{123}\vs=(a_2^\pm,a_3^\pm)$ and $P_{123}^2\vs=(a_3^\pm,a_1^\pm)$, the boundary path
\[v_{\ell_1}\to E^{-1}\Psi_sa_2^\pm\to E^{-1}\Psi_sa_3^\pm\to v_{\ell_1}\]
of $\Delta_s$ is traced by the matrices $E^{-1}\Psi_sP_{123}^{\,i-1}$. By Theorem~\ref{thm:quotient}(i), the simplices $\Delta_s$ represent the $2$-simplices of $X$ modulo $\Gamma$. Thus, our assertion follows from Theorem~\ref{thm:Brown}(ii) and Proposition~\ref{prop:trace}. Finally, the count of $\fg$ is $3+2(2g-4)+|\bZ|+2\delta_{k,2}$, and the number of letters is the number of edges of $Y$ outside the spanning tree $T_Y$.
\end{proof}

\begin{remark}\label{rem:iterate}
The presentation in Theorem~\ref{thm:main} is relative. Each factor $H_\ell$ is a copy of $H(k)$, which is built from $\Zk$, the lattice $\His_{2g-1}(k)$ with its explicit presentation, and the group $\Gamma_{g-1}(k)$, which we take as a whole. To pass to a presentation relative to $\Gamma_{g-2}(k)$, one substitutes a presentation of $\Gamma_{g-1}(k)$, and then writes every element of $\Gamma_{g-1}(k)$ that occurs in the relations, such as $hzh^{-1}$ and $\kappa(z)$ in (E6)--(E8), as a word in its generators. Such words exist, since these elements generate $\Gamma_{g-1}(k)$. However, we do not give them in closed form, and so the iterated presentations are not in closed form either.
\end{remark}

\section{A presentation of \texorpdfstring{$\Gamma_2(k)$}{Gamma 2(k)}}\label{sec:genus2}

Throughout this section, we let $g=2$, $V=\Z^4$ and $X=\PF(V)$. By Theorem~\ref{thm:conn-main}, $X$ is a connected graph. Our strategy is to find a set of closed paths that normally generate $\pi_1(X)$, to show that the paths in finitely many orbits suffice, and then to apply Theorem~\ref{thm:Brown}(ii) to the simply connected complex obtained by attaching $2$-cells along them.

\subsection{Farey complexes}
For a free abelian group $M$ of rank $2$, the \emph{Farey complex} $\Far(M)$ is the simplicial complex whose vertices are the lines of $M$, whose edges are the pairs $\{v^\pm,w^\pm\}$ with $(v,w)$ a basis of $M$, and whose $2$-simplices are the triples $\{v^\pm,w^\pm,(v+w)^\pm\}$ with $(v,w)$ a basis of $M$.

\begin{lemma}\label{lem:fareySC}
The Farey complex $\Far(M)$ is contractible.
\end{lemma}
\begin{proof}
We identify $M$ with $\Z^2=\Z a_1\oplus\Z b_1$, and we define the height of a line $(pa_1+qb_1)^\pm$ to be $\mathrm{ht}(pa_1+qb_1)=|p|+|q|$. For $m\ge1$, let $F_m$ be the full subcomplex of $\Far(M)$ on the vertices of height at most $m$. We will show that each $F_m$ is contractible.

Let $v=pa_1+qb_1$ be primitive of height $m\ge2$. After changing the signs of the coordinates, we may assume that $p,q>0$. Let $(r,s)$ be the solution of $ps-qr=1$ with $0\le r<p$. Then $0<s\le q$, and we put $u=ra_1+sb_1$. Since $\omega(v,u)=1$, the neighbors of $v^\pm$ are the lines $(u+nv)^\pm$ with $n\in\Z$. For $n=0$ and $n=-1$, these are $u^\pm$ and $(v-u)^\pm$, which have height less than $m$ and span a $2$-simplex with $v^\pm$. For all other $n$, the height of $(u+nv)^\pm$ is larger than $m$. Hence, vertices of equal height are never adjacent. Moreover, the simplices that contain $v^\pm$ and otherwise only vertices of smaller height are the two edges joining $v^\pm$ to $u^\pm$ and $(v-u)^\pm$, and the triangle that these edges span. Hence, $F_m$ is obtained from $F_{m-1}$ by attaching, for each vertex of height $m$, a cone over an edge. Since $F_1$ is the edge $\{a_1^\pm,b_1^\pm\}$, it follows by induction that each $F_m$ is contractible. Finally, every map of a sphere into $\Far(M)$ lands in some $F_m$, since spheres are compact. Hence, all homotopy groups of $\Far(M)=\bigcup_mF_m$ vanish, and so $\Far(M)$ is contractible by Whitehead's theorem.
\end{proof}

The proof of Lemma~\ref{lem:fareySC} yields explicit paths, which we now describe.

\begin{construction}[Farey paths]\label{con:farey}
For a primitive vector $v\ne\pm a_1$ in $\Z^2$, we pass repeatedly from $v$ to the neighbor $u$ of smaller height constructed in the proof of Lemma~\ref{lem:fareySC}. Reversing the resulting sequence, and prepending $a_1$ if the descent ends at $\pm b_1$ rather than $\pm a_1$ (in particular $\varphi_2(\pm b_1)=(a_1,b_1)$), we obtain an edge path $\varphi_2(v)=(a_1,\dots,v)$ in the Farey graph starting at $a_1$. Now let $v,w\in V$ be primitive with $\omega(v,w)=0$ and $v^\pm\ne w^\pm$. Put $A=\Theta(v)$ and $w'=A^{-1}w$. Then $w'_{b_1}=\omega(v,w)=0$ by \eqref{eq:extract}. Let $c=\cont(w'_W)$, $y=w'_W/c$ and $\alpha=w'_{a_1}$. If $\varphi_2(\alpha a_1+cb_1)=(x_ia_1+z_ib_1)_i$, we put
\[\varphi(v,w)=\bigl(A(x_ia_1+z_iy)\bigr)_i,\]
and we put $\varphi(v,v)=(v)$.
\end{construction}

Since $(\Q v+\Q w)\cap V=A(\Z a_1\oplus\Z y)$ is a rank $2$ isotropic direct summand, $\varphi(v,w)$ is an edge path of $X$ from $v^\pm$ to $w^\pm$ that lies in $\Far\bigl((\Q v+\Q w)\cap V\bigr)$, and each of its edges is an isotropic frame. This construction uses only $\Theta$ and Farey paths in $\Z^2$, and so it applies verbatim for every $g\ge2$.

\subsection{The building and basis apartments}
A \emph{Lagrangian} is a rank $2$ isotropic direct summand of $V$. An edge $\{v^\pm,w^\pm\}$ of $X$ lies in exactly one Lagrangian, namely $\Z v\oplus\Z w$, and the edges of $X$ in a Lagrangian $\Lambda$ are precisely the edges of $\Far(\Lambda)$. By Lemma~\ref{lem:saturation}, two distinct Lagrangians share at most one line. A \emph{Farey triangle} of $X$ is a $2$-simplex of some $\Far(\Lambda)$.

Let $\bB$ be the order complex of the poset $\cI(V)$ of Lemma~\ref{lem:saturation}. Thus, $\bB$ is the bipartite graph whose vertices are the \emph{points} $v^\pm$ and the Lagrangians, in which $v^\pm$ is joined to $\Lambda$ whenever $v\in\Lambda$. By Lemma~\ref{lem:saturation}, $\bB$ is the Tits building of $\Sp_4(\Q)$~\cite{Tits}. An \emph{apartment} is an $8$-cycle $p_1\Lambda_{12}p_2\Lambda_{23}p_3\Lambda_{34}p_4\Lambda_{41}p_1$ in $\bB$ with distinct vertices. For points $p$ and $q$, we write $p\perp q$ if $\omega(p,q)=0$.

\begin{lemma}\label{lem:GQ}
The following hold.
\begin{enumerate}[label=(\roman*)]
\item If $p$ is a point that does not lie in a Lagrangian $\Lambda$, then exactly one point $q\subset\Lambda$ satisfies $q\perp p$.
\item The graph $\bB$ has no cycles of length $4$ or $6$, and its diameter is at most $4$.
\item In an apartment, we have $p_1\not\perp p_3$ and $p_2\not\perp p_4$. Moreover, $\Q p_2+\Q p_4=(\Q p_1+\Q p_3)^\perp$, and this plane is non-degenerate.
\item Every closed path in $\bB$ is homotopic to a product of conjugates $\delta c\delta^{-1}$ of apartments $c$.
\end{enumerate}
\end{lemma}
\begin{proof}
We work in $\Q^4$.

(i) The subspace $p^\perp$ has dimension $3$, and it does not contain $\Lambda_\Q$, since otherwise $\Lambda_\Q+p$ would be an isotropic subspace of dimension $3$, which contradicts Lemma~\ref{lem:saturation}. Hence, $\Lambda_\Q\cap p^\perp$ is a line.

(ii) A $4$-cycle would give two Lagrangians that share two points. A $6$-cycle $p_1\Lambda_{12}p_2\Lambda_{23}p_3\Lambda_{31}$ would give a point $p_3\not\subset\Lambda_{12}$ with $p_3\perp p_1$ and $p_3\perp p_2$, which contradicts (i). For the diameter, note that distinct points $p\perp q$ have distance $2$. If $p\not\perp q$, we choose a Lagrangian $\Lambda\ni q$. Then $p\not\subset\Lambda$, since $p\not\perp q$, and so by (i) there is a point $q'\subset\Lambda$ with $q'\perp p$. We have $q'\ne p$ and $q'\ne q$. Let $\Lambda_{pq'}=(\Q p+\Q q')\cap V$ be the Lagrangian spanned by $p$ and $q'$. This gives the path $p,\Lambda_{pq'},q',\Lambda,q$ of length $4$. Distances involving Lagrangians are bounded in a similar manner.

(iii) If $p_1\perp p_3$, then $p_3\not\subset\Lambda_{12}$ is orthogonal to the points $p_1,p_2\subset\Lambda_{12}$, which contradicts (i). The same argument shows that $p_2\not\perp p_4$. The rest follows, since $p_2$ and $p_4$ are orthogonal to both $p_1$ and $p_3$.

(iv) We choose paths of length at most $4$ from the base point to each vertex. Then every closed path is homotopic to a product of closed paths of length at most $9$, and hence of length at most $8$, since $\bB$ is bipartite. A cyclically reduced closed path of length at most $8$ contains a cycle, which has length at least $8$ by (ii). Hence, it is an apartment.
\end{proof}

\begin{definition}\label{def:basisapt}
A \emph{basis apartment} is a quadruple $q=(x,y,x',y')$ of vectors in $V$ such that $M_1=\Z x\oplus\Z x'$ is a direct summand, $\omega(x,x')\ne0$, and $(y,y')$ is a basis of $M_1^\perp=\{z\in V\mid\omega(z,M_1)=0\}$. Its \emph{loop} is the closed edge path
\[L(q)=\varphi(x,y)\,\varphi(y,x')\,\varphi(x',y')\,\varphi(y',x)\]
at $x^\pm$, in which each junction vector is listed once. The \emph{discriminant} of $q$ is $d(q)=|\omega(x,x')|\ge1$.
\end{definition}

For a nonzero non-degenerate direct summand $M$ of rank $2$, we write $d(M)=|\omega(u,u')|$, where $(u,u')$ is any basis of $M$. It is apparent that $d(q)=d(M_1)$. For an apartment $c$, we put $d(c)=d\bigl((\Q p_1+\Q p_3)\cap V\bigr)$, which is well defined by Lemma~\ref{lem:GQ}(iii). The following elementary lemma records the properties of the discriminant that we will need.

\begin{lemma}\label{lem:disc}
Let $M$ be a non-degenerate direct summand of $V$ of rank $2$, and let $M^\perp=\{z\in V\mid\omega(z,M)=0\}$. Then $M^\perp$ is a non-degenerate direct summand of rank $2$, $[V:M\oplus M^\perp]=d(M)^2$ and $d(M^\perp)=d(M)$. Moreover, if $r,p\in M$ are linearly independent, then $d(M)$ divides $\omega(r,p)$.
\end{lemma}
\begin{proof}
Since $M$ is a direct summand and $V$ is unimodular, the map $\Phi\colon V\to\Hom(M,\Z)$ given by $z\mapsto\omega(z,-)|_M$ is surjective with kernel $M^\perp$, and so $M^\perp$ is a direct summand of rank $2$. As $M$ is non-degenerate, we have $M\cap M^\perp=0$, and so $M\oplus M^\perp$ has finite index in $V$. Observe that the restriction of $\Phi$ to $M$ is given by the Gram matrix of $\omega|_M$, whose determinant is $d(M)^2$. Consequently, $\Phi(M)$ has index $d(M)^2$ in $\Hom(M,\Z)$. Since the kernel $M^\perp$ of $\Phi$ is contained in $M\oplus M^\perp$, we have $V/(M\oplus M^\perp)\cong\Hom(M,\Z)/\Phi(M)$, and so $[V:M\oplus M^\perp]=d(M)^2$. A comparison of Gram determinants now yields $d(M)^2d(M^\perp)^2=[V:M\oplus M^\perp]^2=d(M)^4$, from which it follows that $d(M^\perp)=d(M)$. Finally, the last assertion follows from the fact that $\omega(r,p)=\det(P)\,\omega(u,u')$, where $(u,u')$ is a basis of $M$ and $P$ is the integral matrix that expresses $(r,p)$ in this basis.
\end{proof}

\subsection{Normal generators of \texorpdfstring{$\pi_1(X)$}{pi1(X)}}
We now establish the main topological input for $g=2$.

\begin{theorem}\label{thm:pi1X}
Every closed edge path in $X$ is homotopic to a product of paths $\delta\beta^{\pm1}\delta^{-1}$, where $\beta$ is either the boundary of a Farey triangle or the loop $L(q)$ of a basis apartment $q$.
\end{theorem}
\begin{proof}
Let $\hat X$ be the $2$-dimensional simplicial complex obtained from $X$ by adding the Farey triangles as $2$-simplices. This is the complex $\mathrm L^\delta(2)$ of Putman~\cite[Definition~6.8]{Putman}, and the complex $\mathrm{IAA}^{(0)}_2$ of~\cite{BPS}. A closed path in $X$ is null-homotopic in $\hat X$ if and only if it is homotopic in $X$ to a product of conjugates of boundaries of Farey triangles~\cite[Chapter~3, Section~6]{Spanier}. Hence, it suffices to show that $\pi_1(\hat X,a_1^\pm)$ is generated by conjugates of the loops $L(q)$. We write $\simeq$ for homotopy relative to endpoints in $\hat X$. Since each $\Far(\Lambda)\subseteq\hat X$ is contractible by Lemma~\ref{lem:fareySC}, any two edge paths in $\Far(\Lambda)$ with the same endpoints satisfy $\simeq$. We break the rest of the argument into the following three steps.

\emph{Step 1. The complex $\hat X$ is homotopy equivalent to $\bB$.} Let $\Face(\hat X)$ be the poset of simplices of $\hat X$, whose order complex is the barycentric subdivision of $\hat X$, and let $f$ be the map $\Face(\hat X)\to\cI(V)$ that sends a simplex to its span. The span of a vertex $v^\pm$ is $\Z v$, and the span of an edge or a Farey triangle is the Lagrangian that contains it. Hence, $f$ is order-preserving. Its lower fiber over $\Z v$ is the single vertex $v^\pm$, and its lower fiber over a Lagrangian $\Lambda$ is $\Face(\Far(\Lambda))$, which is contractible by Lemma~\ref{lem:fareySC}. By Quillen's fiber lemma~\cite[Proposition~1.6]{Quillen}, the induced map $|f|$ from $|\hat X|$ to $|\bB|$ is a homotopy equivalence. In particular, $\pi_1(\hat X)$ is free.

\emph{Step 2. The group $\pi_1(\hat X,a_1^\pm)$ is generated by conjugates of lifts of apartments.} We fix a primitive vector $v_p$ for every point $p$, with $v_{a_1^\pm}=a_1$. For a path $\beta=p_0\Lambda_1p_1\cdots\Lambda_mp_m$ in $\bB$ between points, we put
\[\Lf\beta=\varphi(v_{p_0},v_{p_1})\cdots\varphi(v_{p_{m-1}},v_{p_m}).\]
On the barycentric subdivision, $f$ maps $\varphi(v_{p_{i-1}},v_{p_i})$ to a path that alternates between $\Lambda_i$ and points of $\Lambda_i$. Hence, $f\circ\Lf\beta$ is the path $\beta$ with backtracks of the form $\Lambda_ix\Lambda_i$ inserted, and so $f\circ\Lf\beta\simeq\beta$ in $\bB$. By Lemma~\ref{lem:GQ}(iv), after rotating each apartment and lengthening its conjugating path by one edge, we see that $\pi_1(\bB,\Z a_1)$ is generated by classes $[\delta c\delta^{-1}]$, where $c$ is an apartment that starts at a point and $\delta$ is a path between points. Since $|f|_*$ is an isomorphism and $|f|_*[\Lf\delta\cdot\Lf c\cdot(\Lf\delta)^{-1}]=[\delta c\delta^{-1}]$, it follows that $\pi_1(\hat X,a_1^\pm)$ is generated by conjugates of the loops $\Lf c$.

\emph{Step 3. Each loop $\Lf c$ is a product of conjugates of loops of basis apartments.} For primitive vectors $z,u,z',u'$ with $z,z'\perp u,u'$, we put
\[Q(z,u,z',u')=\varphi(z,u)\,\varphi(u,z')\,\varphi(z',u')\,\varphi(u',z).\]
Let $z_0,\dots,z_n$ be primitive vectors that are orthogonal to $u$ and $u'$. We claim that
\[Q(z_0,u,z_n,u')\simeq\prod_{i=1}^n\delta_i\,Q(z_{i-1},u,z_i,u')\,\delta_i^{-1},\qquad\text{where }\delta_i=\varphi(z_0,u')\,\varphi(u',z_{i-1}).\tag{T}\]
Indeed, in the product on the right, the following products cancel in turn, since each of them is a pair of paths in a single Farey complex. First, $\varphi(u',z_{i-1})\varphi(z_{i-1},u')$ cancels, then $\varphi(u',z_0)\varphi(z_0,u')$, then $\varphi(z_i,u')\varphi(u',z_i)$, and finally $\varphi(u,z_i)\varphi(z_i,u)$. This proves (T).

Now let $c$ be an apartment, and put $v_i=v_{p_i}$. Then $\Lf c=Q(v_1,v_2,v_3,v_4)$. By Lemma~\ref{lem:GQ}(iii), the summand $M_1=(\Q v_1+\Q v_3)\cap V$ is non-degenerate, and $M_2=(\Q v_2+\Q v_4)\cap V$ equals $M_1^\perp$. By Lemma~\ref{lem:fareySC}, we can choose Farey paths $v_1=x_0,\dots,x_n=v_3$ in $M_1$ and $v_2=y_0,\dots,y_m=v_4$ in $M_2$. Applying (T) to the $x_i$, rotating, and then applying (T) to the $y_j$, we express $\Lf c$ as a product of conjugates of rotations of the loops $Q(x_{i-1},y_{j-1},x_i,y_j)=L(x_{i-1},y_{j-1},x_i,y_j)$. Since each $(x_{i-1},y_{j-1},x_i,y_j)$ is a basis apartment, our assertion follows.
\end{proof}

\subsection{Symplectic squares and simple connectivity}
In this subsection, we will show that the closed paths in Theorem~\ref{thm:pi1X} can be replaced by finitely many orbits of closed paths. To this effect, we introduce the following notion. A \emph{symplectic quadruple} is a quadruple $(x,y,x',y')$ of vectors in $V$ such that $\omega(x,x')=\omega(y,y')=1$ and all other pairs of entries are orthogonal. Equivalently, $(x,y,x',y')=A(a_1,a_2,b_1,b_2)$ for some $A\in G$. Note that consecutive entries of the cyclic sequence $x,y,x',y'$ are parts of a symplectic basis and are orthogonal, and so they span edges of $X$. The \emph{square} of $(x,y,x',y')$ is the closed edge path
\[\qd(x,y,x',y')=\bigl(x^\pm,y^\pm,x'^\pm,y'^\pm,x^\pm\bigr).\]
Observe that two of its lines are adjacent in the square if and only if they are orthogonal, and so a square is determined by its set of four lines. We denote by $X^\qd$ the $2$-dimensional CW complex obtained from $\hat X$ by attaching a $2$-cell along each square. Since $G$ permutes the squares, it acts cellularly on $X^\qd$.

Our goal will be to show that $X^\qd$ is simply connected. In order to establish this, we will need the following facts about $\bB$. By Lemma~\ref{lem:GQ}(ii), and since $\bB$ is bipartite, the graph $\bB$ has girth $8$. Consequently, every closed path of length less than $8$ in $\bB$ is null-homotopic. Moreover, a closed path of length $8$ is null-homotopic unless it is cyclically reduced, in which case it is an $8$-cycle with distinct vertices, that is, an apartment. Note also that, by Lemma~\ref{lem:GQ}(iii) and Lemma~\ref{lem:disc}, $d(c)$ does not depend on the pair of opposite points of $c$ that is used to define it. We now prove the following technical lemma, which is the key step in our argument.

\begin{lemma}[Minkowski descent]\label{lem:descent}
Let $q$ be a basis apartment with $d(q)\ge2$. Then $L(q)$ is homotopic in $\hat X$ to a product of paths $\delta\,L(q')^{\pm1}\delta^{-1}$, where each $q'$ is a basis apartment with $d(q')<d(q)$.
\end{lemma}
\begin{proof}
Let $q=(x,y,x',y')$, and put $d=d(q)$, $M_1=\Z x\oplus\Z x'$ and $M_2=M_1^\perp=\Z y\oplus\Z y'$. By Lemma~\ref{lem:disc}, the subgroup $N=M_1\oplus M_2$ has index $d^2$ in $V$. Consider the map $\Psi\colon V\to\Z^4$ given by $r\mapsto\bigl(\omega(r,x),\omega(r,x'),\omega(r,y),\omega(r,y')\bigr)$. Since $V$ is unimodular, $\Psi$ is the composite of the isomorphism $V\cong\Hom(V,\Z)$, the restriction map $\Hom(V,\Z)\to\Hom(N,\Z)$ and the isomorphism $\Hom(N,\Z)\cong\Z^4$ given by the basis $(x,x',y,y')$ of $N$. Hence, $\Psi$ is injective, and its image is a lattice of covolume $[V:N]=d^2$ in $\mathbb R^4$. Observe that the open box $(-d,d)^4$ is convex and symmetric, and that its volume $16d^4$ exceeds $2^4d^2$, as $d\ge2$. By Minkowski's theorem, there exists a nonzero $r\in V$ such that $|\omega(r,p)|<d$ for $p\in\{x,y,x',y'\}$. Dividing $r$ by $\cont(r)$, we may assume without loss of generality that $r$ is primitive.

We now work in $\bB$. Let $c$ be the apartment with points $p_1=x^\pm$, $p_2=y^\pm$, $p_3=x'^\pm$ and $p_4=y'^\pm$, and with Lagrangians $\Lambda_i$ spanned by $p_i$ and $p_{i+1}$, where the indices are taken mod $4$. We choose $v_{p_i}$ to be these four vectors, so that $\Lf c=L(q)$, and hence $|f|_*[L(q)]=[c]$ by Step~2 of the proof of Theorem~\ref{thm:pi1X}. Let $\varrho=r^\pm$, and choose $v_\varrho=r$. For each $i$, we define a path $\sigma_i$ from $\varrho$ to $\Lambda_i$ as follows. If $\varrho\subset\Lambda_i$, then we put $\sigma_i=(\varrho,\Lambda_i)$. Otherwise, Lemma~\ref{lem:GQ}(i) yields a unique point $q_i$ of $\Lambda_i$ that is orthogonal to $\varrho$. Clearly, $q_i\ne\varrho$, and we put $\sigma_i=(\varrho,\Lambda'_i,q_i,\Lambda_i)$, where $\Lambda'_i$ is the Lagrangian spanned by $\varrho$ and $q_i$. By inserting the backtracks $\sigma_i^{-1}\sigma_i$ at the four Lagrangians of $c$, we see that $c$ is homotopic to a product of paths $\delta_ic_i\delta_i^{-1}$, where $\delta_i$ is a path between points and
\[c_i=\sigma_{i-1}\,(\Lambda_{i-1},p_i,\Lambda_i)\,\sigma_i^{-1}\]
is a closed path at $\varrho$ of length at most $8$. In view of the preceding discussion, either $c_i$ is null-homotopic, or it is an apartment whose vertices are, in this order, $\varrho,\Lambda'_{i-1},q_{i-1},\Lambda_{i-1},p_i,\Lambda_i,q_i,\Lambda'_i$. In the latter case, $\varrho$ and $p_i$ are opposite points of $c_i$. Hence, $\omega(r,v_{p_i})\ne0$ by Lemma~\ref{lem:GQ}(iii), and Lemma~\ref{lem:disc} yields $d(c_i)\le|\omega(r,v_{p_i})|<d$.

It remains to lift this decomposition to $\hat X$. Since $|f|_*$ is an isomorphism, and it maps the class of $\Lf\delta_i\,\Lf c_i\,(\Lf\delta_i)^{-1}$ to the class of $\delta_ic_i\delta_i^{-1}$, as in Step~2 of the proof of Theorem~\ref{thm:pi1X}, it follows that $L(q)$ is homotopic in $\hat X$ to a product of conjugates of the loops $\Lf c_i$ with $d(c_i)<d$. Finally, by Step~3 of the same proof, each $\Lf c_i$ is a product of conjugates of rotations of loops $L(q')$, where $q'$ is a basis apartment whose first and third entries are consecutive vectors of a Farey path in $M=(\Q p_1+\Q p_3)\cap V$ or in $M^\perp$, for the apartment $c_i$ with points $p_1,\dots,p_4$. Thus, these entries form a basis of $M$ or of $M^\perp$, and so $d(q')=d(c_i)$ by Lemma~\ref{lem:disc}. As a rotation of $L(q')$ is the loop of a basis apartment with the same discriminant, again by Lemma~\ref{lem:disc}, the result follows.
\end{proof}

We are now ready to prove the main result of this subsection.

\begin{theorem}\label{thm:sc}
The complex $X^\qd$ is simply connected.
\end{theorem}
\begin{proof}
By the proof of Theorem~\ref{thm:pi1X}, the group $\pi_1(\hat X,a_1^\pm)$ is generated by conjugates of loops $L(q)$ of basis apartments $q$. Since the map $\pi_1(\hat X)\to\pi_1(X^\qd)$ is surjective, it suffices to show that each such loop is null-homotopic in $X^\qd$. We argue by induction on $d(q)$, and in view of Lemma~\ref{lem:descent}, it suffices to consider the case when $d(q)=1$. Let $q=(x,y,x',y')$ and $M_1=\Z x\oplus\Z x'$. Then $d(M_1)=1$, and so Lemma~\ref{lem:disc} implies that $V=M_1\oplus M_1^\perp$ and $\varepsilon'=\omega(y,y')=\pm1$. Putting $\varepsilon=\omega(x,x')$, we see that the quadruple $(x,y,\varepsilon x',\varepsilon'y')$ is symplectic, and that its square passes through the four junction lines of $L(q)$. Since $(x,y)$ is part of a basis of $V$, the lines $x^\pm$ and $y^\pm$ span an edge of the Farey complex $\Far(\Z x\oplus\Z y)$, which also contains $\varphi(x,y)$. As this Farey complex is contractible by Lemma~\ref{lem:fareySC} and is contained in $\hat X$, it follows that $\varphi(x,y)$ is homotopic to this edge relative to its endpoints. A similar argument works for the other three segments of $L(q)$. Thus, $L(q)$ is homotopic to the boundary of a square, which is null-homotopic in $X^\qd$, and this completes the proof.
\end{proof}

\subsection{The presentation}
We now describe the relators that correspond to the $2$-cells of $X^\qd$. We first count the Farey triangles modulo $\Gamma$.

\begin{lemma}\label{lem:orbits}
Let $\cS_{\mathrm F}$ be the set of \emph{Farey triangles mod $k$}, that is, the sets $\{\bar x^\pm,\bar y^\pm,(\bar x+\bar y)^\pm\}$ with $(\bar x,\bar y)$ an isotropic frame mod $k$. Let $\cS_\qd$ be the set of \emph{squares mod $k$}, that is, the sets $\{\bar x^\pm,\bar y^\pm,\bar x'^\pm,\bar y'^\pm\}$ with $(\bar x,\bar y,\bar x',\bar y')=\bar g(\bar a_1,\bar a_2,\bar b_1,\bar b_2)$ for some $\bar g\in\Gb$. Then reduction mod $k$ induces bijections from the sets of $\Gamma$-orbits of Farey triangles and of squares of $X$ onto $\cS_{\mathrm F}$ and $\cS_\qd$, respectively, and an element of $\Gamma$ that preserves a Farey triangle or a square fixes its vertices. Moreover, the following hold.
\begin{enumerate}[label=(\alph*)]
\item We have $|\cS_{\mathrm F}|=kJ_4(k)J_2(k)/(6s_k)$.
\item We have $|\cS_\qd|=|\Sp(4,R)|/32$ for $k\ge3$, and $|\cS_\qd|=|\Sp(4,\F_2)|/8=90$ for $k=2$, where $|\Sp(4,R)|=k^{10}\prod_{p\mid k}(1-p^{-2})(1-p^{-4})$.
\end{enumerate}
\end{lemma}
\begin{proof}
First, we note that $G$ acts transitively on the Farey triangles by Proposition~\ref{prop:Witt}(i), and on the squares, since it acts transitively on symplectic quadruples. Arguing as in the proof of Theorem~\ref{thm:quotient}(i), we see that for the bijections, it suffices to show that the stabilizer in $\Gb$ of a standard cell mod $k$ is the reduction of its stabilizer in $G$. Clearly, an element of $\Gamma$ that preserves a cell fixes its vertices, as the lines mod $k$ of a Farey triangle or of a square are distinct.

We first consider the Farey triangle $\Delta_0=\{a_1^\pm,a_2^\pm,(a_1+a_2)^\pm\}$. Its stabilizer in $G$ consists of the elements $m_{(1,2)}(B)A$, where $B\in\GL(2,\Z)$ permutes the lines $e_1^\pm$, $e_2^\pm$ and $(e_1+e_2)^\pm$ of $\Z^2$, and $A\in G_2$. Indeed, an element of $G$ that preserves $\Delta_0$ also preserves $\Z a_1\oplus\Z a_2$, and it acts on this summand by such a matrix $B$. Then the product of $m_{(1,2)}(B)^{-1}$ with this element fixes $a_1$ and $a_2$, and so it lies in $G_2$. Conversely, it is apparent that every such product permutes the three lines. Now suppose that $\bar g\in\Gb$ preserves $\bar\Delta_0$. Then $\bar g$ acts on $R\bar a_1+R\bar a_2$ by a matrix $\bar B$ that is the reduction of such a matrix $B$, where for $k\ge3$ the signs are forced by the third line. Moreover, $\pi(m_{(1,2)}(B))^{-1}\bar g\in\Gb_2$ lifts to $G_2$ by Proposition~\ref{prop:Witt}(iii), as desired.

Next, we consider the square $\qd_0$ of $(a_1,a_2,b_1,b_2)$. Its stabilizer in $G$ is the group $W$ of elements that map each of $a_1,a_2,b_1,b_2$ to $\pm$ one of them. Observe that $W$ acts on the $4$-cycle $a_1^\pm,a_2^\pm,b_1^\pm,b_2^\pm$, and that the elements $P_{12}$ and $J_1\bigl(\begin{smallmatrix}0&-1\\1&0\end{smallmatrix}\bigr)$ act as two reflections whose product has order $4$. Hence, $W$ maps onto the dihedral group of order $8$. The kernel of this map consists of the elements that multiply $a_i$ and $b_i$ by the same sign $\chi_i$, and so it has order $4$, which gives $|W|=32$. Now let $\bar g\in\Gb$ stabilize $\bar\qd_0$. Since $\bar g$ preserves orthogonality, it acts on the $4$-cycle $\bar a_1^\pm,\bar a_2^\pm,\bar b_1^\pm,\bar b_2^\pm$ through the dihedral group. Composing $\bar g$ with an element of $\pi(W)$, we may assume that $\bar g$ fixes each of these lines, so that $\bar g\bar a_i=\chi_i\bar a_i$ and $\bar g\bar b_i=\chi'_i\bar b_i$ with $\chi_i,\chi_i'=\pm1$. Then $\chi_i\chi'_i=\omega(\bar g\bar a_i,\bar g\bar b_i)=1$, from which it follows that $\bar g\in\pi(W)$. Therefore, $\Stab_{\Gb}(\bar\qd_0)=\pi(W)$.

For (a), we observe that there are $kJ_4(k)J_2(k)$ ordered isotropic frames mod $k$ of length $2$. Each Farey triangle mod $k$ arises from $6s_k^2$ of them, and each frame lies in $s_k$ Farey triangles mod $k$, whose third lines are $(\bar x\pm\bar y)^\pm$, and so (a) follows.

For (b), we note that $\pi$ is injective on $W$ for $k\ge3$, and that its kernel on $W$ has order $4$ for $k=2$. Finally, the formula for $|\Sp(4,R)|$ follows from the Chinese remainder theorem and the orders of the groups $\Sp(4,\Z/p^e\Z)$, which establishes (b).
\end{proof}

\begin{construction}\label{con:fareyrel}
Let $s=\{\ell_1<\ell_2<\ell_3\}\in\cS_{\mathrm F}$, let $E=E_{\ell_1}$, and let $\Psi=\Phi^1_{\tilde u}$ with $\bar u=\pi(E)\bar x_{\ell_2}$. Then $\pi(\Psi^{-1}E)\bar x_{\ell_3}=\pm\bar a_1\pm\bar a_2$, and we let $\theta=\pm1$ be the product of the two signs, with $\theta=1$ if $k=2$. The matrices
\[E^{-1}\Psi,\quad E^{-1}\Psi\,m_{(1,2)}\bigl(\begin{smallmatrix}0&1\\1&\theta\end{smallmatrix}\bigr)\quad\text{and}\quad E^{-1}\Psi\,m_{(1,2)}\bigl(\begin{smallmatrix}1&1\\\theta&0\end{smallmatrix}\bigr)\]
trace the boundary of the Farey triangle $E^{-1}\Psi\{a_1^\pm,a_2^\pm,(a_1+\theta a_2)^\pm\}$, which lies over $s$. We let $r_s$ be its relator.
\end{construction}

\begin{construction}\label{con:squarerel}
Let $S_1=I$, and let $S_2,S_3,S_4\in G$ be the elements given by
\begin{align*}
S_2&\colon a_1\mapsto a_2,\ a_2\mapsto b_1,\ b_1\mapsto b_2,\ b_2\mapsto-a_1,\\
S_3&\colon a_1\mapsto b_1,\ a_2\mapsto b_2,\ b_1\mapsto-a_1,\ b_2\mapsto-a_2,\\
S_4&\colon a_1\mapsto b_2,\ a_2\mapsto a_1,\ b_1\mapsto-a_2,\ b_2\mapsto b_1.
\end{align*}
Then $S_1\vs,\dots,S_4\vs$ are the oriented edges $(a_1^\pm,a_2^\pm)$, $(a_2^\pm,b_1^\pm)$, $(b_1^\pm,b_2^\pm)$ and $(b_2^\pm,a_1^\pm)$ of $\qd_0$. Now let $s\in\cS_\qd$. Let $\ell_1$ be the smallest line of $s$, let $\ell_3$ be the unique line of $s$ that is not orthogonal to $\ell_1$, and let $\ell_2<\ell_4$ be the remaining two lines. Put $\bar x=\bar x_{\ell_1}$ and $\bar y=\bar x_{\ell_2}$, and let $\bar x'\in\ell_3$ and $\bar y'\in\ell_4$ be the elements with $\omega(\bar x,\bar x')=\omega(\bar y,\bar y')=1$. Let $\bar g\in\Gb$ be the element with $\bar g(\bar a_1,\bar a_2,\bar b_1,\bar b_2)=(\bar x,\bar y,\bar x',\bar y')$, let $E=E_{\ell_1}$, and put $\Psi_s^\qd=\lift\bigl(\pi(E)\bar g\bigr)$. By Proposition~\ref{prop:tree}(i), $\pi(E)\bar g$ fixes $\bar a_1$, and so $\Psi_s^\qd\in G_1$ by Proposition~\ref{prop:Witt}(iii). Hence, the matrices $E^{-1}\Psi^\qd_sS_i$ for $i=1,\dots,4$ trace the boundary of the square $E^{-1}\Psi^\qd_s\qd_0$ from $v_{\ell_1}$, and this square lies over $s$. We let $r^\qd_s$ be its relator.
\end{construction}

\begin{theorem}\label{thm:genus2}
Let $k\ge2$. Then
\[\Gamma_2(k)\cong\bigl\langle H_\ell\ (\ell\in\cL),\ t_\varepsilon\ (\varepsilon\in\cE^+\setminus T_Y)\bigm|(\mathrm E),\ r_s\ (s\in\cS_{\mathrm F}),\ r^\qd_s\ (s\in\cS_\qd)\bigr\rangle,\]
where each $H_\ell$ is a copy of $H(k)$, we put $t_\varepsilon=1$ for $\varepsilon\in T_Y$, (E) denotes the closed-form relations (E1)--(E5) of Proposition~\ref{prop:Egeneral}, of which (E4) and (E5) occur only for $k=2$, and the $r_s$ and $r^\qd_s$ are the relators of Constructions~\ref{con:fareyrel} and~\ref{con:squarerel}. The isomorphism is given by $[h]_\ell\mapsto E_\ell^{-1}hE_\ell$ and $t_\varepsilon\mapsto g_\varepsilon$. This presentation is finite relative to $\SL(2,\Z)[k]$. It has $|\cL|$ factors, $|\cE|-|\cL|+1$ letters, $(3+2\delta_{k,2})|\cE|$ relations (E), $|\cS_{\mathrm F}|$ Farey relators and $|\cS_\qd|$ square relators. Moreover, without the relators $r_s$ and $r^\qd_s$, the presentation defines the fundamental group $\Gt_2(k)$ of the graph of groups on $Y_2(k)$ with vertex groups $H(k)$ and edge groups $K(k)\cong\Sym_2(k\Z)\rtimes \Zk^2$, and the sequence
\[1\to\pi_1(X)\to\Gt_2(k)\to\Gamma_2(k)\to1\]
is exact, where $\pi_1(X)$ is free.
\end{theorem}

\begin{proof}
We wish to apply Theorem~\ref{thm:Brown}(ii) to the action of $\Gamma$ on $X^\qd$, which is simply connected by Theorem~\ref{thm:sc}. Note that the $1$-skeleton of $X^\qd$ is $X$, on which $\Gamma$ acts without inversions by Theorem~\ref{thm:quotient}(ii). Arguing as in the proof of Theorem~\ref{thm:main}, we see that the group defined by the factors, the letters and the relations (E) is Brown's group $\Gt$, and so the exact sequence follows from Theorem~\ref{thm:Brown}(i). The $2$-cells of $X^\qd$ are the Farey triangles and the squares. By Lemma~\ref{lem:orbits}, the cells of Constructions~\ref{con:fareyrel} and~\ref{con:squarerel} represent them modulo $\Gamma$, and their boundary paths start in $V_T$. Thus, the presentation follows from Theorem~\ref{thm:Brown}(ii) and Proposition~\ref{prop:trace}. Finally, the counts follow from Theorem~\ref{thm:quotient}(iii), Proposition~\ref{prop:H2gens} and Lemma~\ref{lem:orbits}, and this completes the proof.
\end{proof}

\begin{remark}\label{rem:absolute}
The presentation of Theorem~\ref{thm:genus2} depends on $\SL(2,\Z)[k]$ only through the factors $H_\ell$ and the elements of $\SL(2,\Z)[k]$ in (E1)--(E5). We have treated it as a black box, but its structure is known from Kulkarni~\cite{Kulkarni}, who works in $\mathrm{PSL}(2,\Z)$. For $k\ge3$, we have $-I\notin\SL(2,\Z)[k]$, and so $\SL(2,\Z)[k]$ is isomorphic to its image $\bar\Gamma(k)$ in $\mathrm{PSL}(2,\Z)$. This image is torsion-free, hence free, of rank $r_k=1+d_k/6$ by~\cite[(7.1.1), (7.1.2)]{Kulkarni}, where $d_k=\frac{k^3}{2}\prod_{p\mid k}(1-p^{-2})$ is its index. For example, $r_3=3$, $r_4=5$ and $r_5=11$. For $k=2$, we have $\SL(2,\Z)[2]=\{\pm I\}\times F$ with $F$ free of rank $2$. By~\cite[Theorem~6.1]{Kulkarni}, a Farey symbol for $\bar\Gamma(k)$ gives an explicit free basis $\mathrm{Fr}_k$ of integer matrices, and such a symbol exists for $k\ge4$ by~\cite[Theorem~12.2]{Kulkarni}, with the cases $k=2,3$ in~\cite[(12.8)]{Kulkarni}. Taking $Q_1=\SL(2,\Z)[k]$ in Proposition~\ref{prop:H1pres}(iii), the group $H(k)$ is generated by $C$, $\xi_{a_2}$, $\xi_{b_2}$ and $\mathrm{Fr}_k$, that is, by $r_k+3$ elements for $k\ge3$, and by $7$ elements for $k=2$ (these together with $-1_W$ and $\zeta$).
\end{remark}

\subsection{The number of square relators}
The presentation of Theorem~\ref{thm:genus2} is far from minimal. We now derive a lower bound on the number of square relators that are needed from Borel--Serre duality and recent work of Capovilla-Searle~\cite{CS} on the top-degree cohomology of $\Gamma_2(p)$.

\begin{proposition}\label{prop:lowerbound}
Let $k\ge2$, and let $\mathrm{Sel}{}\subseteq\cS_\qd$ be such that the factors, the letters, the relations (E), the relators $r_s$ for $s\in\cS_{\mathrm F}$, and the relators $r^\qd_s$ for $s\in\mathrm{Sel}$ present $\Gamma_2(k)$. Then
\[|\mathrm{Sel}|\ \ge\ \dim_\Q H^4(\Gamma_2(k),\Q).\]
If $k=p$ is prime, then the right side is at least $t(p)$, where $t(2)=16$, and for $p\ge3$,
\[t(p)=p^4+p(p+1)(p^2+1)(p-3)+\tfrac14(p+1)^2(p^2+1)(p-3)^2\ \ge\ p^4\Bigl(\frac{p-1}{2}\Bigr)^2.\]
\end{proposition}
\begin{proof}
Let $\mathrm{Pth}_{\mathrm{Sel}}$ consist of the Farey triangle boundaries of Construction~\ref{con:fareyrel} and the square boundaries of Construction~\ref{con:squarerel} for $s\in\mathrm{Sel}$. By Theorem~\ref{thm:Brown}(i), the normal closure in $\Gt$ of the relators of the paths in $\mathrm{Pth}_{\mathrm{Sel}}$ corresponds to the subgroup of $\pi_1(X)$ generated by the classes of the paths $\delta(\gamma\alpha)^{\pm1}\delta^{-1}$ with $\gamma\in\Gamma$ and $\alpha\in\mathrm{Pth}_{\mathrm{Sel}}$. Since the presentation defines $\Gamma$, this subgroup is all of $\pi_1(X)$. Filling in the Farey triangles kills their boundaries, and so $H_1(\hat X,\Z)$ is generated by the classes of the translates $\gamma\alpha$ of the square boundaries $\alpha\in\mathrm{Pth}_{\mathrm{Sel}}$. By Step 1 of the proof of Theorem~\ref{thm:pi1X}, the map $|f|$ is a $\Gamma$-equivariant homotopy equivalence from $|\hat X|$ to $|\bB|$. Hence, $H_1(\hat X,\Z)\cong H_1(\bB,\Z)=\St$, the Steinberg module of $\Sp_4(\Q)$, as $\Z[\Gamma]$-modules. It follows that the coinvariants $(\St\otimes\Q)_\Gamma$ are spanned by $|\mathrm{Sel}|$ elements. The group $\Gamma_2(k)$ has a torsion-free subgroup of finite index, and the virtual cohomological dimension of $\Sp(4,\Z)$ is $4$. Hence, Borel--Serre duality~\cite[Theorem~11.4.2]{BoS} with rational coefficients gives $H^4(\Gamma_2(k),\Q)\cong(\St\otimes\Q)_\Gamma$, and the inequality follows.

Suppose now that $k=p$ is prime. By~\cite[Theorem~A]{CS}, $H^4(\Gamma_2(p),\Q)$ surjects onto $\tilde H_1(|\bB|/\Gamma_2(p),\Q)$. For $p\ge3$, the rank of the latter group is $t(p)$. Indeed, this is the case $n=2$ of~\cite[Corollary~8.4]{CS}, where we sum over the empty flag, the $(p+1)(p^2+1)$ points, the $(p+1)(p^2+1)$ Lagrangians and the $(p+1)^2(p^2+1)$ flags of $\F_p^4$. The lower bound for $t(p)$ is~\cite[Corollary~C]{CS}. For $p=2$, every $\pm$-orientation over $\F_2$ is trivial, and so the quotient is the building of $\Sp(4,\F_2)$~\cite[Proposition~4.11]{CS}. By the Solomon--Tits theorem, its reduced first homology is free of rank $2^4=16$, the order of a Sylow $2$-subgroup of $\Sp(4,\F_2)$.
\end{proof}

For example, we have $t(3)=81$ and $t(5)=3121$. Thus, the number of square relators that are needed grows at least like $p^6$. By Lemma~\ref{lem:orbits}(b), the number of square relators in Theorem~\ref{thm:genus2} is $p^4(p^2-1)(p^4-1)/32$ for $p\ge3$, which grows like $p^{10}$. The number of Farey relators, which equals $p(p^4-1)(p^2-1)/12$ for $p\ge3$, grows like $p^7$. We do not know a minimal sufficient set of square relators. For $p=3$, Hoffman and Weintraub~\cite{HW} showed that $\dim_\Q H^4(A_2(3),\Q)=81$ for the Siegel modular variety $A_2(3)$ of degree $2$ and level $3$ (see also~\cite[Section~2.1]{Arslan}). Since $\Gamma_2(3)$ is torsion-free, its rational cohomology agrees with that of $A_2(3)$, and so the lower bound of Proposition~\ref{prop:lowerbound} equals $81=t(3)$. In particular, the surjection of~\cite[Theorem~A]{CS} is an isomorphism for $p=3$.

\section{Application to groups containing \texorpdfstring{$\Gamma_g(k)$}{Gamma g(k)}}\label{sec:app}

Throughout this section, we let $g\ge2$, and we keep the notation of Sections~\ref{sec:level}--\ref{sec:genus2}. Let $\mathrm{Pres}_g(k)$ denote the presentation of $\Gamma=\Gamma_g(k)$ in Theorem~\ref{thm:main} for $g\ge3$, and in Theorem~\ref{thm:genus2} for $g=2$. We denote by $\iota$ its isomorphism onto $\Gamma$, which is given by $[h]_\ell\mapsto E_\ell^{-1}hE_\ell$ and $t_\varepsilon\mapsto g_\varepsilon$.

Block matrices are written with respect to the basis $(a_1,\dots,a_g,b_1,\dots,b_g)$, which is a reordering of the basis $(a_1,b_1,\dots,a_g,b_g)$ of Section~\ref{sec:level}. We write $\gamma\in G$ in block form $\bigl(\begin{smallmatrix}A_{11}&A_{12}\\A_{21}&A_{22}\end{smallmatrix}\bigr)$, to avoid a clash with the element $C$ of Section~\ref{sec:stab}, and we put
\[\Gamma_{g,0}(k)=\{\gamma\in G\mid A_{21}\equiv0\}\quad\text{and}\quad\Gamma_{g,1}(k)=\{\gamma\in G\mid A_{21}\equiv0,\ A_{11}\equiv A_{22}\equiv I\}.\]
Thus, $\Gamma_{g,0}(k)$ is the stabilizer of the Lagrangian $\bar L_0=R\bar a_1+\dots+R\bar a_g$ mod $k$, and $\Gamma_{g,1}(k)$ fixes each $\bar a_i$. In the definition of $\Gamma_{g,1}(k)$, the condition $A_{22}\equiv I$ is automatic, since $A_{22}\equiv(A_{11}^{\mathsf T})^{-1}$ whenever $A_{21}\equiv0$. Some authors require $A_{12}\equiv0$ instead of $A_{21}\equiv0$, and the two versions are conjugate by $\bigl(\begin{smallmatrix}0&I\\-I&0\end{smallmatrix}\bigr)$. Since $\pi$ is surjective, we have $\Gamma\subseteq\Gamma_{g,1}(k)\subseteq\Gamma_{g,0}(k)$, with
\begin{gather*}
\Gamma_{g,0}(k)/\Gamma\cong\bar P=\Bigl\{\bigl(\begin{smallmatrix}\bar A&\bar B\\0&(\bar A^{\mathsf T})^{-1}\end{smallmatrix}\bigr)\Bigm|\bar A\in\GL(g,R),\ \bar A^{-1}\bar B\in\Sym_g(R)\Bigr\}\quad\text{and}\\
\Gamma_{g,1}(k)/\Gamma\cong\bar U=\Bigl\{\bigl(\begin{smallmatrix}I&S\\0&I\end{smallmatrix}\bigr)\Bigm|S\in\Sym_g(R)\Bigr\}.
\end{gather*}
Hence, $\bar U\cong\Sym_g(R)$, and $\bar P\cong\bar U\rtimes\GL(g,R)$, where $A$ acts by $S\mapsto ASA^{\mathsf T}$. Our approach is to present any group between $\Gamma$ and $G$ by extending $\mathrm{Pres}_g(k)$ using Lemma~\ref{lem:ext}. For this purpose, we need a way to write elements of $\Gamma$ as words in $\mathrm{Pres}_g(k)$.

\subsection{Words for elements of \texorpdfstring{$\Gamma_g(k)$}{Gamma g(k)}}
By Construction~\ref{con:farey}, if $v,w\in V$ are primitive with $\omega(v,w)=0$, then $\varphi(v,w)$ is an edge path of $X$ from $v^\pm$ to $w^\pm$ whose edges are isotropic frames. We first construct elements of $\Gamma$ that move the vertices of $T$ to prescribed vertices.

\begin{construction}\label{con:gammax}
Let $x\in V$ be primitive, and let $\ell=\bar x^\pm$ be its line mod $k$. Put $B=\Theta(x)$ and $\bar g=\pi(B)^{-1}\pi(E_\ell)^{-1}$. Since $\pi(E_\ell)^{-1}\bar a_1=\bar x_\ell=\pm\bar x$, we have $\bar g\bar a_1=\chi\bar a_1$ for some $\chi=\pm1$. Let $q=D_\chi\lift(D_\chi\bar g)$ as in Proposition~\ref{prop:Witt}(iii), so that $qa_1=\chi a_1$, and put $\gamma_x=BqE_\ell$. Then $\pi(\gamma_x)=I$ and $\gamma_xv_\ell=Bqa_1^\pm=x^\pm$.
\end{construction}

\begin{construction}\label{con:word}
Let $\gamma\in\Gamma$ and $u=\gamma a_1$. If $u=\pm a_1$, put $\wdd(\gamma)=[\gamma]_{\ell_0}$. Otherwise, let $z=a_2$ if $u_{a_2}=u_{b_2}=0$, and let $z=(u_{a_2}a_2+u_{b_2}b_2)/\gcd(u_{a_2},u_{b_2})$ otherwise. Then $\omega(a_1,z)=\omega(z,u)=0$, and so $\varphi(a_1,z)$ followed by $\varphi(z,u)$ is an edge path $a_1^\pm=w_0^\pm,\dots,w_N^\pm=u^\pm$ in $X$. Apply Construction~\ref{con:trace} with $A_i=\Theta(w_{i-1},w_i)$, and put $\wdd(\gamma)=\hat g_1\cdots\hat g_N\,[\gamma_N^{-1}\gamma]_{\ell_0}$.
\end{construction}

\begin{proposition}\label{prop:word}
For every $\gamma\in\Gamma$, the element $\wdd(\gamma)$ is a word in the generators of $\mathrm{Pres}_g(k)$, and $\iota(\wdd(\gamma))=\gamma$.
\end{proposition}
\begin{proof}
Since $E_{\ell_0}=I$, the path starts at $a_1^\pm=v_{\ell_0}$. By Proposition~\ref{prop:trace}, $\iota(\hat g_i)$ equals $h_ig_\varepsilon=g_i$ in the first case of Construction~\ref{con:trace}, and $h_ig_\varepsilon^{-1}=g_i$ in the second case. Hence, $\iota(\hat g_1\cdots\hat g_N)=\gamma_N$. Moreover, $u^\pm=t(\eta_N)=\gamma_Nv_{m_N}$, where $m_N=\bar u^\pm=\bar a_1^\pm=\ell_0$, since $\gamma\in\Gamma$. Hence, $\gamma_N^{-1}\gamma$ lies in $\Gamma$ and fixes $a_1^\pm$, and so it lies in $\Gamma_{v_{\ell_0}}=H(k)$ by Proposition~\ref{prop:tree}(iii). It follows that $\wdd(\gamma)$ is a word in the generators of $\mathrm{Pres}_g(k)$, and $\iota(\wdd(\gamma))=\gamma_N\gamma_N^{-1}\gamma=\gamma$. The case $u=\pm a_1$ is the same with $N=0$.
\end{proof}

\subsection{Presentations of groups containing \texorpdfstring{$\Gamma_g(k)$}{Gamma g(k)}}
We are now in a position to state our main result in this section.

\begin{theorem}\label{thm:app}
Let $g,k\ge2$, and let $\Delta$ be a group with $\Gamma\subseteq\Delta\subseteq G$. Let $\bar Q=\pi(\Delta)=\langle Y\mid\bS\rangle$, and for $y\in Y$ choose $y^*\in\Delta$ with $\pi(y^*)=y$, for instance $y^*=\lift(y)$. For $y\in Y$ and $\ell\in\cL$, let $\ell'=(y\bar x_\ell)^\pm$ and $\delta_{y,\ell}=\gamma_x$ with $x=y^*E_\ell^{-1}a_1$, as in Construction~\ref{con:gammax}, and put
\[\alpha_{y,\ell}(h)=E_{\ell'}\,\delta_{y,\ell}^{-1}\,y^*E_\ell^{-1}\,h\,E_\ell\,y^{*-1}\delta_{y,\ell}\,E_{\ell'}^{-1}\quad\text{for }h\in H(k).\]
Then $\alpha_{y,\ell}$ is an automorphism of $H(k)$, and
\begin{multline*}
\Delta\cong\bigl\langle H_\ell\ (\ell\in\cL),\ t_\varepsilon\ (\varepsilon\in\cE^+\setminus T_Y),\ y^*\ (y\in Y)\bigm|\mathrm{Pres}_g(k),\\ s(Y^*)=\wdd\bigl(s(Y^*)\bigr)\ (s\in\bS),\\
y^*[h]_\ell\,y^{*-1}=\wdd(\delta_{y,\ell})\,[\alpha_{y,\ell}(h)]_{\ell'}\wdd(\delta_{y,\ell})^{-1}\ (h\in \mathrm{Gen}_H),\\
y^*t_\varepsilon y^{*-1}=\wdd\bigl(y^*g_\varepsilon y^{*-1}\bigr)\bigr\rangle,
\end{multline*}
where $y$ runs over $Y$, $\ell$ over $\cL$, $h$ over a fixed finite generating set $\mathrm{Gen}_H$ of $H(k)$, for instance the generators of Proposition~\ref{prop:H1pres}(iii) together with a finite generating set of $\Gamma_{g-1}(k)$, and $\varepsilon$ over $\cE^+\setminus T_Y$. The isomorphism extends $\iota$, and it sends each letter $y^*$ to the matrix $y^*$.
\end{theorem}
\begin{proof}
Since $\Gamma=\ker\pi$ is normal in $G$, we have $\Delta=\pi^{-1}(\bar Q)$ and $\Delta/\Gamma\cong\bar Q$. We apply Lemma~\ref{lem:ext} with $N=\Gamma$ and the presentation $\mathrm{Pres}_g(k)$. To this end, we must write the lifted relators and the conjugates of the generators of $\mathrm{Pres}_g(k)$ as words in $\mathrm{Pres}_g(k)$.

First, each $s(Y^*)$ maps to $1$ in $\bar Q$, and so it lies in $\Gamma$. By Proposition~\ref{prop:word}, it is represented by $\wdd(s(Y^*))$. Similarly, $y^*g_\varepsilon y^{*-1}$ lies in $\Gamma$, and it is represented by $\wdd(y^*g_\varepsilon y^{*-1})$.

Next, we consider the factors. We have $\iota(H_\ell)=\Gamma_{v_\ell}$ and $y^*\Gamma_{v_\ell}y^{*-1}=\Gamma_{x^\pm}$. The line of $x$ mod $k$ is $\pm\pi(y^*)\bar x_\ell=\pm y\bar x_\ell$, and so by Construction~\ref{con:gammax}, $\delta=\delta_{y,\ell}$ satisfies $\delta v_{\ell'}=x^\pm$. Hence, $\delta^{-1}\Gamma_{x^\pm}\delta=\Gamma_{v_{\ell'}}=E_{\ell'}^{-1}H(k)E_{\ell'}$, which shows that $\alpha_{y,\ell}$ is an automorphism of $H(k)$. Moreover, by Proposition~\ref{prop:word},
\[y^*\,\iota([h]_\ell)\,y^{*-1}=\delta\,\iota\bigl([\alpha_{y,\ell}(h)]_{\ell'}\bigr)\,\delta^{-1}=\iota\bigl(\wdd(\delta)\,[\alpha_{y,\ell}(h)]_{\ell'}\wdd(\delta)^{-1}\bigr).\]
These are the relations of Lemma~\ref{lem:ext} for the generating set $\mathrm{Gen}_H$ of each factor $H_\ell$, and so our assertion follows.

\end{proof}

We now specialize Theorem~\ref{thm:app} to the groups $\Gamma_{g,1}(k)$ and $\Gamma_{g,0}(k)$. For $1\le i\le j\le g$, let $\upsilon_{ij}\in G$ be the element that fixes every basis vector except $b_i$ and $b_j$, and sends $b_i\mapsto b_i+a_j$ and $b_j\mapsto b_j+a_i$. In particular, $\upsilon_{ii}$ sends $b_i\mapsto b_i+a_i$. In block form, $\upsilon_{ij}=\bigl(\begin{smallmatrix}I&S_{ij}\\0&I\end{smallmatrix}\bigr)$, where $S_{ii}=E_{ii}$ and $S_{ij}=E_{ij}+E_{ji}$ for $i<j$. The $\upsilon_{ij}$ commute, and their images generate $\bar U$, with the presentation
\[\bar U=\bigl\langle\bar\upsilon_{ij}\ (i\le j)\bigm|\bar\upsilon_{ij}^{\,k}=1,\ [\bar\upsilon_{ij},\bar\upsilon_{pq}]=1\bigr\rangle\cong(\Z/k\Z)^{g(g+1)/2}.\]
Each $\upsilon_{ij}^k$ fixes every $a_r$ and lies in $\Gamma$, and so it lies in $H(k)$. Explicitly, we have $\upsilon_{11}^k=C$, $\upsilon_{1j}^k=\xi_{a_j}$ for $j\ge2$, and $\upsilon_{ij}^k\in\Sp(W)[k]=\Gamma_{g-1}(k)$ for $i,j\ge2$.

\begin{corollary}\label{cor:Gamma1}
Taking $Y=\{\bar\upsilon_{ij}\}$ and $y^*=\upsilon_{ij}$ in Theorem~\ref{thm:app}, we obtain
\begin{multline*}
\Gamma_{g,1}(k)\cong\bigl\langle H_\ell,\ t_\varepsilon,\ \upsilon_{ij}\ (1\le i\le j\le g)\bigm|\mathrm{Pres}_g(k),\ [\upsilon_{ij},\upsilon_{pq}]=1,\ \upsilon_{ij}^k=[\upsilon_{ij}^k]_{\ell_0},\\
\text{and the conjugation relations of Theorem~\ref{thm:app}}\bigr\rangle.
\end{multline*}
Compared with $\mathrm{Pres}_g(k)$, this presentation has $g(g+1)/2$ additional letters. The additional relations are $\binom{g(g+1)/2}{2}$ commutator relations, $g(g+1)/2$ power relations, and, for each $\upsilon_{ij}$, one family of relations for each factor and one relation for each letter $t_\varepsilon$. Moreover, for $\ell=\ell_0$ we have $\ell'=\ell_0$, $\delta_{y,\ell_0}=I$ and $\alpha_{y,\ell_0}(h)=\upsilon_{ij}h\upsilon_{ij}^{-1}$.
\end{corollary}
\begin{proof}
The relators of $\bar U$ lift to $[\upsilon_{ij},\upsilon_{pq}]=I$, whose word is empty, and to $\upsilon_{ij}^k\in H(k)$, whose word is $[\upsilon_{ij}^k]_{\ell_0}$. For $\ell=\ell_0$, we have $x=\upsilon_{ij}a_1=a_1$, and Construction~\ref{con:gammax} gives $B=\Theta(a_1)=I$, $\bar g=I$, $q=\lift(I)=I$ and $\delta_{y,\ell_0}=I$. The rest follows from Theorem~\ref{thm:app}.
\end{proof}

\begin{corollary}\label{cor:Gamma0}
Let $\GL(g,R)=\langle Y_M\mid\mathrm{Rel}_M\rangle$ be any presentation. For $\bar A\in\GL(g,R)$, let $\bar m(\bar A)=\bigl(\begin{smallmatrix}\bar A&0\\0&(\bar A^{\mathsf T})^{-1}\end{smallmatrix}\bigr)\in\bar P$ and $m_{\bar A}=\lift(\bar m(\bar A))$. Then $\bar P$ is generated by the $\bar\upsilon_{ij}$ and the $\bar m(\bar A)$ with $\bar A\in Y_M$, subject to the relations of $\bar U$, the relations $\mathrm{Rel}_M$, and the relations
\[\bar m(\bar A)\,\bar\upsilon_{ij}\,\bar m(\bar A)^{-1}=\prod_{p\le q}\bar\upsilon_{pq}^{\,n_{pq}},\qquad\text{where }n_{pq}=\bigl(\bar AS_{ij}\bar A^{\mathsf T}\bigr)^\circ_{pq}.\]
Consequently, Theorem~\ref{thm:app} with $y^*=\upsilon_{ij}$ and $y^*=m_{\bar A}$ yields a presentation of $\Gamma_{g,0}(k)$, which extends that of Corollary~\ref{cor:Gamma1} by the letters $m_{\bar A}$ for $\bar A\in Y_M$ and the corresponding relations of Theorem~\ref{thm:app}.
\end{corollary}
\begin{proof}
We have $\bar P=\bar U\rtimes\bar m(\GL(g,R))$, and a direct computation shows that
\[\bar m(\bar A)\bigl(\begin{smallmatrix}I&S\\0&I\end{smallmatrix}\bigr)\bar m(\bar A)^{-1}=\bigl(\begin{smallmatrix}I&\bar AS\bar A^{\mathsf T}\\0&I\end{smallmatrix}\bigr).\]
Hence, the presentation of $\bar P$ follows from Lemma~\ref{lem:ext}, applied to this split extension. In Theorem~\ref{thm:app}, the lifted relators of $\bar U$ are treated as in Corollary~\ref{cor:Gamma1}. Finally, the lift of each conjugation relator of $\bar P$ lies in $\Gamma$, and the map $\wdd$ rewrites it as a word in $\mathrm{Pres}_g(k)$.
\end{proof}

\section{Examples}\label{sec:examples}

In this section, we illustrate the results of Section~\ref{sec:genus2} in the two smallest cases, namely $g=2$ and $k=2,3$. In both cases, the quotient complex $Y_2(k)$ is the collinearity graph of a classical generalized quadrangle, and the Farey and square relators can be described in terms of its geometry.

\subsection{The case \texorpdfstring{$g=k=2$}{g=k=2}}\label{sec:ex2}
Since $-1\equiv1$ mod $2$, a line mod $2$ is a single nonzero vector of $\F_2^4$, and by Remark~\ref{rem:regular} two distinct lines span an edge of $Y_2(2)$ exactly when they are orthogonal. Hence, $Y_2(2)$ is the collinearity graph of the symplectic generalized quadrangle $W(2)$, whose points are the $15$ nonzero vectors of $\F_2^4$ and whose lines are the $15$ Lagrangian planes. Each point is orthogonal to $6$ others, and so $Y_2(2)$ has $15\cdot6/2=45$ edges, in agreement with Theorem~\ref{thm:quotient}(iii). A Farey triangle mod $2$ is a set $\{\bar x,\bar y,\bar x+\bar y\}$ with $\omega(\bar x,\bar y)=0$, that is, the set of nonzero vectors of a Lagrangian plane. So the $15$ Farey relators $r_s$ correspond to the $15$ lines of $W(2)$, in agreement with Lemma~\ref{lem:orbits}(a). Similarly, a square mod $2$ is a set of four nonzero vectors that form a symplectic basis of $\F_2^4$ up to order, that is, an ordinary quadrangle, or apartment, of $W(2)$. So the $90$ square relators $r^\qd_s$ correspond to the $90$ apartments of $W(2)$, in agreement with Lemma~\ref{lem:orbits}(b). In total, the presentation of Theorem~\ref{thm:genus2} has $15$ factors, $31$ letters, $45\cdot5=225$ edge relations and $105$ relators. Without the Farey and square relators, it defines the fundamental group $\Gt_2(2)$ of a graph of groups on $Y_2(2)$ with $15$ vertex groups $H(2)$ and $45$ edge groups $K(2)\cong\Sym_2(2\Z)\rtimes Z(2)^2$.

The neighbors of $\ell_0=\bar a_1$ are the $6$ vectors $\bar x$ with $\bar x_{b_1}=0$ and $\bar x_W\ne0$, and they are the children of $\ell_0$ in $T_Y$. Each of the remaining $8$ vectors $\bar x$ has $\bar x_{b_1}=1$. For such $\bar x$, the plane $\bar x^\perp\cap\bar a_1^\perp$ contains three nonzero vectors, none of which equals $\bar a_1$ or $\bar x$, and so $\bar x$ is adjacent to a child of $\ell_0$. Hence, $T_Y$ has depth $2$, with $6$ children and $8$ grandchildren of $\ell_0$, and $45-14=31$ edges lie outside $T_Y$.

We have $H(2)=Z(2)\times\bigl(\His_3(2)\rtimes\SL(2,\Z)[2]\bigr)$, where $\His_3(2)$ is generated by $C$, $\xi_{a_2}$ and $\xi_{b_2}$ with $C$ central and $[\xi_{a_2},\xi_{b_2}]=C^4$, and where $\SL(2,\Z)[2]=\Sp(W)[2]$ acts on $W=\Z a_2\oplus\Z b_2$. We use $\SL(2,\Z)[2]$ as a black box, and we write $\tau=\tau_{2,a_2}$ for the element that sends $b_2\mapsto b_2+2a_2$ and fixes $a_2$. By Proposition~\ref{prop:H1pres}(iii), applied with the single factor $Q_1=\SL(2,\Z)[2]$ and no letters, we have
\begin{multline*}H(2)=\Bigl\langle \SL(2,\Z)[2],\ \zeta,\ C,\ \xi_{a_2},\ \xi_{b_2}\Bigm|\zeta^2=1,\ \zeta,C\text{ central},\ [\xi_{a_2},\xi_{b_2}]=C^4,\\ y\xi_{a_2}y^{-1}=C^{-2pr}\xi_{a_2}^{\,p}\xi_{b_2}^{\,r},\ y\xi_{b_2}y^{-1}=C^{-2qs}\xi_{a_2}^{\,q}\xi_{b_2}^{\,s}\Bigr\rangle,\end{multline*}
where the last two relations hold for every $y=\bigl(\begin{smallmatrix}p&q\\r&s\end{smallmatrix}\bigr)\in\SL(2,\Z)[2]$, or equivalently for $y$ in a generating set. They are the relations $y\xi_\nu y^{-1}=\NF(0,2y\nu)$ of Proposition~\ref{prop:H1pres}(ii), with $ya_2=pa_2+rb_2$ and $yb_2=qa_2+sb_2$. If $\SL(2,\Z)[2]$ is replaced by any presentation, then these relations are imposed on its generators. Thus, the presentation of Theorem~\ref{thm:genus2} for $g=k=2$ depends on $\SL(2,\Z)[2]$ only as described in Remark~\ref{rem:absolute}.

We now describe the edge relations along the six edges of $T_Y$ that start at $\ell_0$. Let $\ell$ be a child of $\ell_0$, let $\varepsilon=(\ell_0,\ell)$, and write $\bar x_\ell=\alpha\bar a_1+\bar y$, where $\alpha\in\{0,1\}$ and $\bar y\in W/2W$ is nonzero. Then $\bar u=\bar x_\ell$ in Construction~\ref{con:edge}, and $\tilde u=\alpha a_1+\tilde y$, where $\tilde y\in\{a_2,b_2,a_2+b_2\}$ is the standard representative of $\bar y$. Hence, $\alpha_\varepsilon=\alpha$ and $h_\varepsilon a_2=\tilde y$. We put $w_\ell=h_\varepsilon b_2$, and observe that $\omega(\tilde y,w_\ell)=1$. Since $\varepsilon$ is an edge of $T_Y$, Proposition~\ref{prop:edgedata}(ii) shows that $\lambda_\varepsilon=I$, and so $v=a_2$, $\beta=0$ and $x'=0$ in Proposition~\ref{prop:Egeneral}. Moreover, $u=\tilde y$ and $x=-\alpha w_\ell$. As $\alpha^2=\alpha$ and $t_\varepsilon=1$, the relations (E1)--(E5) for $\varepsilon$ become
\begin{gather*}
[C]_{\ell_0}=[\tau]_\ell,\quad\bigl[A(2\alpha,2\alpha\tilde y,\tau_{2,\tilde y})\bigr]_{\ell_0}=[C]_\ell,\quad\bigl[A(4\alpha,2\tilde y,1)\bigr]_{\ell_0}=[\xi_{a_2}]_\ell,\\
\bigl[A(0,-2\alpha w_\ell,-1_W)\bigr]_{\ell_0}=[\zeta\cdot(-1_W)]_\ell\quad\text{and}\quad\bigl[\zeta A(0,-2\alpha w_\ell,-1_W)\bigr]_{\ell_0}=[-1_W]_\ell.
\end{gather*}
In particular, for $\ell=\bar a_2$, we have $\alpha=0$, $\tilde y=a_2$, $h_\varepsilon=\Theta(a_2)=I$, $\Phi_\varepsilon=I$ and $E_\ell=P_{12}$, and these relations reduce to
\begin{gather*}[C]_{\ell_0}=[\tau]_\ell,\quad[\tau]_{\ell_0}=[C]_\ell,\quad[\xi_{a_2}]_{\ell_0}=[\xi_{a_2}]_\ell,\\ [-1_W]_{\ell_0}=[\zeta\cdot(-1_W)]_\ell\quad\text{and}\quad[\zeta\cdot(-1_W)]_{\ell_0}=[-1_W]_\ell.\end{gather*}
Thus, $H_{\ell_0}$ and $H_\ell$ are amalgamated along $K(2)\cong\Sym_2(2\Z)\rtimes Z(2)^2$, through the automorphism of $K(2)$ given by conjugation by $P_{12}$, which is the description of Proposition~\ref{prop:H2gens}. This matches the geometry, since $v_\ell=(P_{12}^{-1}a_1)^\pm=a_2^\pm$ and $\Gamma_{v_\ell}=P_{12}H(2)P_{12}$.

By a theorem of Sato~\cite[Corollary~2.2]{Sato}, $H_1(\Gamma_2(2),\Z)\cong(\Z/4\Z)^4\oplus(\Z/2\Z)^6$ is finite. The edge relations account for part of this. For every edge of $T_Y$ we have $\lambda_\varepsilon=I$, so that $v=a_2$ and $\beta=0$, and (E1) identifies the class of $\tau$ in the target factor with the class of $C$ in the source factor. The latter has order dividing $4$, since $C^4=[\xi_{a_2},\xi_{b_2}]$. By Proposition~\ref{prop:lowerbound}, at least $t(2)=16$ of the $90$ square relators are needed to present $\Gamma_2(2)$.

\subsection{The case \texorpdfstring{$g=2$}{g=2} and \texorpdfstring{$k=3$}{k=3}}\label{sec:ex3}
Since $\F_3^\times=\{\pm1\}$, a line mod $3$ is the same as a point of the projective space $\mathbb P^3(\F_3)$. Moreover, by Remark~\ref{rem:regular}, two distinct lines span an edge of $Y_2(3)$ exactly when they are orthogonal. Hence, $Y_2(3)$ is the collinearity graph of the symplectic generalized quadrangle $W(3)$, whose $40$ points are the points of $\mathbb P^3(\F_3)$ and whose $40$ lines are the Lagrangian planes of $\F_3^4$. Each point $\ell$ is orthogonal to the $12$ other points of the projective plane $\mathbb P(\ell^\perp)$, and so $Y_2(3)$ has $40\cdot12/2=240$ edges, in agreement with Theorem~\ref{thm:quotient}(iii).

Observe that each Lagrangian plane of $\F_3^4$ contains four points, and that any three of them form a Farey triangle mod $3$. Indeed, if two of the points are $\bar x^\pm$ and $\bar y^\pm$, then the remaining two points are $(\bar x+\bar y)^\pm$ and $(\bar x-\bar y)^\pm$. Consequently, the Farey triangles mod $3$ are the triples of points on the lines of $W(3)$. It follows that there are $40\cdot4=160$ of them, in agreement with Lemma~\ref{lem:orbits}(a). Similarly, a square mod $3$ determines an ordinary quadrangle, or apartment, of $W(3)$. Conversely, let $p_1,p_2,p_3,p_4$ be the points of an apartment of $W(3)$, in cyclic order. Since opposite points of an apartment are not orthogonal, as in Lemma~\ref{lem:GQ}(iii), we can choose $\bar x\in p_1$, $\bar x'\in p_3$, $\bar y\in p_2$ and $\bar y'\in p_4$ with $\omega(\bar x,\bar x')=\omega(\bar y,\bar y')=1$. Then $(\bar x,\bar y,\bar x',\bar y')$ is a symplectic quadruple mod $3$. Thus, the $1620$ square relators correspond to the $1620$ apartments of $W(3)$, in agreement with Lemma~\ref{lem:orbits}(b). In total, the presentation of Theorem~\ref{thm:genus2} for $k=3$ has $40$ factors, $240-39=201$ letters, $240\cdot3=720$ edge relations, $160$ Farey relators and $1620$ square relators.

The children of $\ell_0=\bar a_1^\pm$ are the $12$ points $\bar x^\pm$ with $\bar x_{b_1}=0$ and $\bar x_W\ne0$. Each of the remaining $27$ points has a representative $\bar x$ with $\bar x_{b_1}=1$. For such $\bar x$, the plane $\bar x^\perp\cap\bar a_1^\perp$ contains four points, none of which equals $\ell_0$ or $\bar x^\pm$, since $\omega(\bar a_1,\bar x)=1$. Each of these four points is a child of $\ell_0$, and so $\bar x^\pm$ is adjacent to a child of $\ell_0$. Hence, $T_Y$ has depth $2$, with $12$ children and $27$ grandchildren of $\ell_0$.

Since $Z(3)$ is trivial, we have $H(3)=\His_3(3)\rtimes\SL(2,\Z)[3]$, where $\His_3(3)$ is generated by $C$, $\xi_{a_2}$ and $\xi_{b_2}$ with $C$ central and $[\xi_{a_2},\xi_{b_2}]=C^6$. By Remark~\ref{rem:absolute}, the group $\SL(2,\Z)[3]$ is free of rank $3$, and we treat it as a black box, as in Section~\ref{sec:ex2}. Applying Proposition~\ref{prop:H1pres}(iii) as before, we obtain
\begin{multline*}H(3)=\Bigl\langle \SL(2,\Z)[3],\ C,\ \xi_{a_2},\ \xi_{b_2}\Bigm|C\text{ central},\ [\xi_{a_2},\xi_{b_2}]=C^6,\\ y\xi_{a_2}y^{-1}=C^{-3pr}\xi_{a_2}^{\,p}\xi_{b_2}^{\,r},\ y\xi_{b_2}y^{-1}=C^{-3qs}\xi_{a_2}^{\,q}\xi_{b_2}^{\,s}\Bigr\rangle,\end{multline*}
where the last two relations hold for every $y=\bigl(\begin{smallmatrix}p&q\\r&s\end{smallmatrix}\bigr)\in\SL(2,\Z)[3]$. Moreover, by Proposition~\ref{prop:H2gens}, the edge group $K(3)\cong\Sym_2(3\Z)\cong\Z^3$ is free abelian on $C$, $\tau_{3,a_2}$ and $\xi_{a_2}$, and so only the relations (E1)--(E3) occur.

Let $\ell$ be a child of $\ell_0$, let $\varepsilon=(\ell_0,\ell)$, and write $\bar x_\ell=\alpha\bar a_1+\bar y$, where $\alpha\in\{0,1\}$ and $\bar y\in W/3W$ is nonzero. Then $\tilde u=\alpha a_1+\tilde y$, where $\tilde y$ is the lift of $\bar y$ given by Definition~\ref{def:lift}. Arguing as in Section~\ref{sec:ex2}, we see that $\alpha_\varepsilon=\alpha$, $u=\tilde y$ and $\lambda_\varepsilon=I$. Hence, the relations (E1)--(E3) for $\varepsilon$ become
\[[C]_{\ell_0}=[\tau_{3,a_2}]_\ell,\quad\bigl[A(3\alpha^2,3\alpha\tilde y,\tau_{3,\tilde y})\bigr]_{\ell_0}=[C]_\ell\quad\text{and}\quad\bigl[A(6\alpha,3\tilde y,1)\bigr]_{\ell_0}=[\xi_{a_2}]_\ell.\]
For instance, for $\bar x_\ell=\bar a_1+\bar b_2$, we have $\alpha=1$ and $\tilde y=b_2$. On the other hand, for $\bar x_\ell=\bar a_1+2\bar b_2$, the standard representative $(0,2)$ of $\bar y$ is not primitive, and case (iii) of Definition~\ref{def:lift} gives $\tilde y=3a_2+2b_2$. In this case, the second relation reads $\bigl[A(3,9a_2+6b_2,\tau_{3,3a_2+2b_2})\bigr]_{\ell_0}=[C]_\ell$.

We conclude this section by showing that the abelianization of $\Gamma_2(3)$ is nontrivial at the prime $2$, although the level is odd. This brings us to the following proposition.

\begin{proposition}\label{prop:H1level3}
The group $H_1(\Gamma_2(3),\Z)$ surjects onto $(\Z/3\Z)^{10}\oplus\Z/2\Z$.
\end{proposition}
\begin{proof}
First, we show that $\Gamma_2(3)/\Gamma_2(9)$ is elementary abelian of order $3^{10}$. Every element of $\Gamma_2(3)$ has the form $I+3X$ for an integral matrix $X$, and we have $(I+3X)(I+3Y)\equiv I+3(X+Y)$ mod $9$. Moreover, the identity $(I+3X)^{\mathsf T}J_\omega(I+3X)=J_\omega$, where $J_\omega$ is the matrix of $\omega$, reduces mod $3$ to $X^{\mathsf T}J_\omega+J_\omega X\equiv0$. Hence, the map $I+3X\mapsto X$ mod $3$ is an injective homomorphism from $\Gamma_2(3)/\Gamma_2(9)$ into the Lie algebra $\mathfrak{sp}_4(\F_3)$, which has dimension $10$. Since $\pi$ is surjective at level $9$ by Proposition~\ref{prop:Witt}(iii), this map is also surjective. Next, by the Chinese remainder theorem, we have $\Sp(4,\Z/18\Z)\cong\Sp(4,\Z/9\Z)\times\Sp(4,\F_2)$. Since $\pi$ is surjective at level $18$, it follows that $\Gamma_2(3)$ maps onto $\Gamma_2(3)/\Gamma_2(9)\times\Sp(4,\F_2)$. Finally, $\Sp(4,\F_2)$ is isomorphic to the symmetric group $S_6$, whose abelianization is $\Z/2\Z$, and the result follows.
\end{proof}

Note that the summand $\Z/2\Z$ in Proposition~\ref{prop:H1level3} is analogous to the fact that the abelianization of $\Sp(4,\Z)$ is $\Z/2\Z$. Finally, by Proposition~\ref{prop:lowerbound} and the computation of Hoffman and Weintraub recalled in Section~\ref{sec:genus2}, at least $81$ of the $1620$ square relators are needed to present $\Gamma_2(3)$.

\section*{Tool use}

In preparing this work, the authors used Claude to improve the exposition and verify some arguments in Section~\ref{sec:examples}. The authors take full responsibility for the content of the manuscript.

\bibliographystyle{amsplain}
\bibliography{Reference}

\end{document}